\documentclass[11pt,a4paper,reqno]{amsart}

\usepackage[T1]{fontenc}
\usepackage{lmodern}
\usepackage[margin=2.5cm]{geometry}
\usepackage{amssymb,mathtools}

\usepackage[pagebackref]{hyperref}
\usepackage{amsrefs}
\usepackage{xcolor}
\definecolor{darkblue}{rgb}{0.0, 0.0, 0.55}
\hypersetup{
   colorlinks=true,
   linkcolor=darkblue,
   citecolor=darkblue,
   urlcolor=darkblue,
   linktoc=page,
   pdfauthor={Hayato Miyazaki}
}

\allowdisplaybreaks[1]
\numberwithin{equation}{section}

\newcommand{\C}{\mathbb{C}}
\newcommand{\R}{\mathbb{R}}
\newcommand{\N}{\mathbb{N}}
\renewcommand{\le}{\leqslant}
\renewcommand{\ge}{\geqslant}

\let\Re\relax
\DeclareMathOperator{\Re}{Re}
\let\Im\relax
\DeclareMathOperator{\Im}{Im}

\DeclarePairedDelimiter{\abs}{\lvert}{\rvert}
\DeclarePairedDelimiter{\norm}{\lVert}{\rVert}

\providecommand\given{}
\DeclarePairedDelimiterX\set[1]{\{}{\}}{%
\renewcommand\given{\nonscript\:\delimsize\vert\nonscript\:\mathopen{}}%
#1
}

\makeatletter
\let\abs@mathtools\abs
\let\norm@mathtools\norm
\let\set@mathtools\set
\renewcommand{\abs}{\@ifstar{\abs@mathtools}{\@ifnextchar[{\abs@mathtools}{\abs@mathtools*}}}
\renewcommand{\norm}{\@ifstar{\norm@mathtools}{\@ifnextchar[{\norm@mathtools}{\norm@mathtools*}}}
\renewcommand{\set}{\@ifstar{\set@mathtools}{\@ifnextchar[{\set@mathtools}{\set@mathtools*}}}

\renewcommand{\paragraph}{\@startsection{paragraph}{4}{\z@}%
   {-.65\baselineskip plus -.15\baselineskip}{-.5em}%
   {\normalfont\normalsize\itshape}}
\makeatother

\theoremstyle{plain}
\newtheorem{theorem}{Theorem}[section]
\newtheorem{lemma}[theorem]{Lemma}
\newtheorem{proposition}[theorem]{Proposition}
\newtheorem{corollary}[theorem]{Corollary}

\theoremstyle{remark}
\newtheorem{remark}[theorem]{Remark}

\title[Modified scattering for the subcritical NLS]{The initial value scattering problem for one-dimensional defocusing nonlinear Schrödinger equations with subcritical long-range nonlinearities}

\author[H. Miyazaki]{Hayato Miyazaki}
\address[]{Teacher Training Courses, Faculty of Education, Kagawa University,\newline Takamatsu, Kagawa \mbox{760-8522}, Japan}
\email{miyazaki.hayato@kagawa-u.ac.jp}
\date{}

\begin{document}
\begin{abstract}
We study the initial value problem for the one-dimensional defocusing
nonlinear Schr\"odinger equation with a subcritical long-range nonlinearity.
Hayashi, Kaikina and Naumkin~\cite{HKN99} identified the leading phase correction under weighted analyticity assumptions and a polynomial lower bound on the modulus of the data.
In this paper we prove $L^{2}$ modified scattering with a unique asymptotic profile for nonlinearities of degree strictly between $13/5$ and $3$.
We assume only that the initial datum is small in $L^{2}$ with a quadratic spatial weight. This allows the datum to vanish and requires no spatial  derivatives.
Kawamoto and Mizutani~\cite{KM26} introduced a modified energy for solutions with a prescribed asymptotic profile.
We adapt their energy to recover the amplitude of the asymptotic profile from the solution itself and thereby determine the phase correction.
\end{abstract}

\maketitle

\section{Introduction}
We consider the one-dimensional defocusing nonlinear Schr\"odinger equation
\begin{equation}\label{eq:nls}
\begin{cases}
   \displaystyle i\partial_{t} u+ \frac{1}{2} \partial_{x}^{2}u =\lambda|u|^{2\sigma}u, & (t,x)\in\R\times\R, \\
   u(0,x)=u_{0}(x), & x\in\R,
\end{cases}
\end{equation}
where $u=u(t,x)$ is the complex-valued unknown, $\lambda>0$ and $\sigma>0$.
Let $U(t)=e^{it\partial_{x}^{2}/2}$ be the free Schr\"odinger group.
The decay estimate $\norm{U(t)f}_{\infty} \lesssim t^{-1/2} \norm{f}_{1}$ for $t>0$
suggests that the nonlinear coefficient $\lambda |u|^{2\sigma}$ is of order $t^{-\sigma}$.
For $\sigma>1$, this rate is integrable at infinity, so we expect $u(t)$ to approach a free solution in $L^{2}$ as $t\to\infty$.
This behavior is called short-range scattering.
For $0<\sigma\le1$, the rate $t^{-\sigma}$ is no longer integrable.
In this long-range regime, we expect $u(t)$ to approach a free solution in $L^{2}$ after a nonlinear phase correction.
Integrating $t^{-\sigma}$ in time suggests a logarithmic correction for $\sigma=1$ (the critical cubic case) and a correction of order $t^{1-\sigma}$ for $0<\sigma<1$.
We seek conditions on the initial datum under which the solution admits an $L^{2}$ asymptotic profile with this phase correction.

For $1/2<\sigma\le1$, Barab \cite{Barab84} ruled out $L^{2}$ scattering for nonzero smooth solutions with weighted initial data, assuming suitable regularity and decay of the free solution.
For $\sigma=1$, Hayashi and Naumkin \cite{HN98} showed that a logarithmic
phase correction gives the asymptotic behavior for small weighted Sobolev data.
In fact, smallness in a weighted $L^2$ space suffices
for this conclusion (see
\cite{HN06}).
For $1/2<\sigma<1$, Hayashi, Kaikina and Naumkin
\cite{HKN99} determined an asymptotic profile with a phase correction of order $t^{1-\sigma}$.
They assumed weighted analytic bounds on $e^{-ix^{2}/2}u(1,x)$ and a polynomial lower
bound on $|u(1,x)|$ (see Section~\ref{subsec:direct-hkn-data}).
In this paper we prove $L^{2}$ modified scattering for the defocusing equation with $4/5<\sigma<1$ whenever $\norm{u_{0}}_{2}+\norm{x^{2}u_{0}}_{2}$ is sufficiently small.
This condition allows $u_{0}$ to vanish and requires no spatial derivatives of $u_{0}$.

A complementary question is to construct a solution with a prescribed asymptotic profile.
For the one-dimensional cubic equation, Ozawa \cite{Ozawa91} constructed such solutions with a logarithmic phase correction.
For $2/\sqrt{7}<\sigma<1$, Kawamoto and Mizutani \cite{KM26} constructed solutions even when the prescribed profile has zeros (see Section~\ref{sec:direct-literature}).

In the initial value problem, we must determine the asymptotic profile from $u_{0}$.
To study the phase correction, we factor out the decay and the quadratic oscillation of the free Schr\"odinger evolution along each ray $x=ty$.
For $t\ge1$, we write
\[
   u(t,ty) = (it)^{-\frac{1}{2}}e^{\frac{ity^{2}}{2}}v(t,y).
\]
If $u$ is a solution to \eqref{eq:nls}, then $v$ satisfies
\begin{equation} \label{eq:ray-nls}
      i\partial_{t} v+\frac{1}{2t^{2}} \partial_{y}^{2} v
   =\lambda t^{-\sigma}|v|^{2\sigma}v.
\end{equation}
Omitting the dispersive term gives an ordinary differential equation at each fixed $y$.
Writing its solution as $z=re^{i\theta}$ where $r>0$, we obtain $r_{t}=0$ and $\theta_{t}=-\lambda t^{-\sigma}r^{2\sigma}$.
Thus the solution with $z(1,y)=W(y)$ is
\[
   z(t,y)=e^{-i\lambda\Lambda_{\sigma}(t)|W(y)|^{2\sigma}}W(y),
\]
where
\[
   \Lambda_{\sigma}(t)=\int_{1}^{t} s^{-\sigma}\,ds=
\begin{cases}
   \log t,&\sigma=1,\\[4pt]
   \displaystyle \frac{t^{1-\sigma}-1}{1-\sigma},&0<\sigma<1 .
\end{cases}
\]
We say that $u$ exhibits $L^{2}$ modified scattering if there exists a profile
$W\in L^{2}(\R)$ such that $\norm{v(t)-z(t)}_{2}\to0$ as $t\to\infty$.
Since the ODE preserves $|z|$, only the dispersive
term in \eqref{eq:ray-nls} can change $|v|$.
To determine the limiting amplitude $|W|$, we first show that $|v(t)|$
converges in $L^2$. For this, it suffices to prove that
$t^{-2}\norm{v_{yy}(t)}_{2}$ is integrable in time.

For $\sigma=1$, Gronwall's inequality yields sufficiently slow polynomial growth of $\norm{v_{yy}(t)}_{2}$ to ensure this integrability when $\norm{v(t)}_{\infty}$ is uniformly small.
For $1/2<\sigma<1$, however, the resulting growth bound is exponential in $t^{1-\sigma}$ and no longer guarantees integrability (see Section~\ref{subsec:outline}).

To improve this bound, one might first cancel the nonlinear term in \eqref{eq:ray-nls} by multiplying $v$ by the phase factor
\[
   \exp\!\left(i\lambda\int_1^t s^{-\sigma}|v(s,y)|^{2\sigma}\,ds\right).
\]
However, differentiating this factor twice in $y$
introduces $\partial_{y}^{2}(|v|^{2\sigma})$, which can be unbounded near a simple zero of $v$ even when $v$ is smooth.
Kawamoto and Mizutani \cite{KM26} introduced a modified energy for perturbations of a prescribed asymptotic profile.
We adapt their energy to the equation for $v_{y}$ obtained by linearizing
\eqref{eq:ray-nls} around $v$ itself. This allows us to control $v_{yy}$
and hence determine the limiting amplitude $|W|$ without differentiating
the phase factor twice.

\subsection{Main results}
For $s \ge 0$,
we use the weighted space
\[
   \mathcal{F}H^{s}
   \coloneqq \set{f\in L^{2}(\R) \given |x|^{s}f\in L^{2}(\R)},\qquad \norm{f}_{\mathcal{F}H^{s}} \coloneqq \norm{f}_{2}+\norm{|x|^{s}f}_{2}.
\]
Let $I\subset\R$ be an interval containing $0$.
We say that a function $u \colon I \times \R \rightarrow \C$ is a solution to \eqref{eq:nls} on $I$ if $u \in C(I;L^{2})$
and $u$ satisfies
\[
   u(t)=U(t)u_{0}
      -i\lambda\int_{0}^{t} U(t-s)|u(s)|^{2\sigma}u(s)\,ds
\]
in $L^{2}$ for all $t \in I$.
We call $u$ global if $I=\R$.
The main result of this paper is the following:
\begin{theorem}[Modified scattering for small initial data]\label{thm:main}
Let $\lambda>0$ and $4/5<\sigma<1$. Then
there exists $\varepsilon_{0}>0$ such that if
$\varepsilon \coloneqq \norm{u_{0}}_{\mathcal{F}H^{2}} \le\varepsilon_{0}$, then
\eqref{eq:nls} admits a unique global solution
$u\in C(\R;L^{2})$ with $U(-\cdot)u(\cdot)\in C(\R;\mathcal{F}H^{2})$.
Moreover, there exists a unique $W \in L^{2}\cap L^{\infty}$
such that
\begin{equation}\label{eq:uas}
   u(t,x)
   = (it)^{-\frac{1}{2}} e^{\frac{ix^{2}}{2t}} W\!\left(\frac{x}{t}\right)
  \exp\!\left[-i\lambda\abs{W\!\left(\frac{x}{t}\right)}^{2\sigma} \frac{t^{1-\sigma}-1}{1-\sigma}\right] + O \left( \varepsilon t^{1-\frac{3}{2}\sigma} \right)
\end{equation}
as $t \rightarrow \infty$ in $L^{2}$.
\end{theorem}

In Remark~\ref{rem:fourier}, we also derive the asymptotic behavior of the Fourier profile $\mathcal{F}U(-t)u(t)$.

Set $J(t)=U(t)xU(-t)$, so that $J(t)^{k}=U(t)x^{k}U(-t)$ for $k=1,2$.
For a free solution, $\norm{J(t)^{k} U(t)u_{0}}_{2} = \norm{x^{k}u_{0}}_{2}$ holds for every $t\ge0$.
In contrast, the solution given by Theorem~\ref{thm:main} satisfies
\begin{align}
   \norm{u(t)}_{\infty} &\le C \varepsilon  t^{-\frac{1}{2}}, \label{eq:u-decay}\\
   \norm{J(t)u(t)}_{2}&\le C\varepsilon t^{1-\sigma},\label{eq:j-bound}\\
   \norm{J(t)^{2}u(t)}_{2}&\le C\varepsilon t^{1-\frac{\sigma}{2}} \label{eq:j2-bound}
\end{align}
for all $t\ge1$.
The following lower bounds hold for data of arbitrary size.
In particular, \eqref{eq:j-bound} is sharp for every nonzero datum in Theorem~\ref{thm:main}.
\begin{proposition}[Lower bounds for the weighted norms]\label{prop:weight-growth}
Assume $\lambda>0$, $1/2<\sigma<1$, and $0\ne u_0\in\mathcal{F}H^{2}$.
Let $u\in C(\R;L^{2})$ be a global solution of \eqref{eq:nls} with
$U(-\cdot)u(\cdot)\in C(\R;\mathcal{F}H^{2})$.
Then there exist $c>0$ and $T\ge1$, depending on $\lambda$, $\sigma$ and $u_0$,
such that for all $t\ge T$,
\begin{align*}
   \norm{J(t)u(t)}_{2} &\ge c\,t^{1-\sigma}, \\
   \norm{J(t)^{2}u(t)}_{2} &\ge c\,t^{2-2\sigma}.
\end{align*}
\end{proposition}

Lemma~\ref{lem:physical} ensures the existence and uniqueness of such a solution
without any smallness assumption on $u_0$.
To prove Proposition~\ref{prop:weight-growth}, we first use a first-order
energy estimate to show that a fixed bounded interval retains a positive amount of the mass of $v$.
The weighted momentum identity then yields $\norm{v_y(t)}_2\ge c t^{1-\sigma}$
for large $t$. The second lower bound follows from
$\norm{v_y}_2^2\le\norm{v}_2\norm{v_{yy}}_2$.

\begin{remark}\label{rem:weight-growth}
For nonzero data in Theorem~\ref{thm:main}, the lower exponent $2-2\sigma$
for the second weighted norm and the upper exponent $1-\sigma/2$ in \eqref{eq:j2-bound} differ by $3\sigma/2-1$. These bounds leave its sharp growth rate undetermined.

Let $\lambda>0$, $2/3<\sigma\le4/5$ and $\varepsilon=\norm{u_{0}}_{\mathcal{F}H^{2}}\le1$.
Suppose in addition that the corresponding global solution $u$ satisfies
\[
   \norm{J(t)^{2}u(t)}_{2}\le M\varepsilon t^{2-2\sigma}
   \qquad\text{for all }t\ge1
\]
for some $M>0$.
Then there exists a unique $W\in L^{2}\cap L^{\infty}$ satisfying \eqref{eq:uas}
(see Section~\ref{subsec:profile}).
\end{remark}

\subsection{Outline of the proof}\label{subsec:outline}
The phase correction in \eqref{eq:uas} depends only on $|W|$.
We therefore determine $|W|$ as the $L^{2}$ limit of $r(t)=|v(t)|$ before correcting the phase.
Set $h=v_{y}$ and $k=v_{yy}$.
Our main task is to prove
\[
   \norm{k(t)}_{2}\lesssim\varepsilon t^{1-\sigma/2},\qquad
   \norm{v(t)}_{\infty}\lesssim\varepsilon
\]
for any $t\ge1$.
The first bound makes the $L^{2}$ norm of the dispersive term in \eqref{eq:ray-nls} integrable in time.
We use the second to estimate the error in replacing $r^{2\sigma}$ by $|W|^{2\sigma}$.

\paragraph{Direct estimate of the second derivative}
For $F(z)=|z|^{2\sigma}z$ and $1/2<\sigma\le1$, the chain rule and
the Gagliardo--Nirenberg inequality give
\begin{equation}\label{eq:power-second-derivative}
   \norm{\partial_{y}^{2}F(v)}_{2}
   \lesssim \norm{v}_{\infty}^{2\sigma}\norm{k}_{2}
      +\norm{v}_{\infty}^{2\sigma-1}\norm{h}_{4}^{2}
   \lesssim \norm{v}_{\infty}^{2\sigma}\norm{k}_{2}.
\end{equation}
Suppose for the moment that $\norm{v(t)}_{\infty}\lesssim\varepsilon$.
We differentiate the Duhamel formula for $v$ twice in $y$.
Since the free propagator for \eqref{eq:ray-nls} is unitary on $L^{2}$,
we see from \eqref{eq:power-second-derivative} that
\[
   \norm{k(t)}_{2}\le \norm{k(1)}_{2}
      +C\varepsilon^{2\sigma}\int_{1}^{t}s^{-\sigma}\norm{k(s)}_{2}\,ds.
\]
Gronwall's inequality then gives
\[
   \norm{k(t)}_{2}\le\norm{k(1)}_{2}
   \exp\bigl(C\varepsilon^{2\sigma}\Lambda_{\sigma}(t)\bigr).
\]
For $\sigma=1$, we have $\Lambda_{1}(t)=\log t$, so
$\norm{k(t)}_{2}\le\norm{k(1)}_{2}t^{C\varepsilon^{2}}$
(cf.~\cite{LS06}).
Thus $t^{-2}\norm{k(t)}_{2}$ is integrable at infinity if $C\varepsilon^{2}<1$.
For $1/2<\sigma<1$, however, the exponential factor grows faster than
any power of $t$, so this estimate no longer implies integrability.

For $1/2<s\le1$, the estimate
\[
   \norm{F(v)}_{H^s}\lesssim \norm{v}_\infty^{2\sigma}\norm{v}_{H^s}
\]
leads to the same exponential factor in the Gronwall bound for
$\norm{v(t)}_{H^s}$.
By Remark~\ref{rem:fourier}, this norm coincides with the $H^s$ norm of
the Fourier profile $\mathcal{F}U(-t)u(t)$ used by Hayashi and Naumkin
\cites{HN98,HN06} in the cubic case.

\paragraph{Cancellation in the modified energy}
To improve the growth bound for $\norm{k(t)}_2$, we seek an energy
for $h=v_y$ that controls $t^{\sigma-2}\norm{k(t)}_2^2$.
The advantage of working with the second derivative $k=v_{yy}$
is that the evolution of the mass density $\rho=r^2$ allows us
to cancel a nonlinear term quadratic in $k$.
Indeed, by \eqref{eq:ray-nls},
\[
   \rho_{t}=-t^{-2}\Im(\bar{v}k).
\]
We choose the weight $t^{\sigma-2}$ so that the factor $t^{-\sigma}$ in
\eqref{eq:ray-nls} becomes $t^{-2}$, as in the identity for $\rho_t$.

Differentiating \eqref{eq:ray-nls} in $y$, we obtain
\begin{equation}\label{eq:linearized-h}
   ih_{t}+\frac{1}{2t^{2}}h_{yy}
   =\lambda t^{-\sigma}\bigl(|v|^{2\sigma}h
   +2\sigma |v|^{2\sigma-2}\Re(\bar{v}h)v\bigr).
\end{equation}
The second term on the right extends continuously to zero at $v=0$, since
\[
   \bigl||v|^{2\sigma-2}\Re(\bar{v}h)v\bigr|
   \le |v|^{2\sigma}|h|.
\]
Differentiating \eqref{eq:linearized-h} once more in $y$, we obtain
two terms involving $k$ on the right-hand side,
\[
   \lambda t^{-\sigma}r^{2\sigma}k,\qquad
   2\sigma\lambda t^{-\sigma}r^{2\sigma-2}\Re(\bar{v}k)v.
\]
To compute the nonlinear contribution to the time derivative of
$\frac12 t^{\sigma-2}\norm{k}_2^2$, we multiply by $\bar{k}$ and take
the imaginary part. Since the first term becomes real after multiplication
by $\bar{k}$, only the second contributes a term quadratic in $k$, namely
\[
   -2\sigma\lambda t^{-2}B(t),\qquad
   B(t)=\int_{\R}r^{2\sigma-2}\Re(\bar{v}k)\Im(\bar{v}k)\,dy.
\]
Even under the desired bounds on $\norm{v(t)}_{\infty}$ and $\norm{k(t)}_2$,
estimating this contribution in absolute value yields only
\[
   t^{-2}|B(t)|
   \le t^{-2}\norm{v(t)}_{\infty}^{2\sigma}\norm{k(t)}_2^2
   \lesssim\varepsilon^{2\sigma+2}t^{-\sigma}.
\]
Since $t^{-\sigma}$ is not integrable at infinity, we seek to cancel this contribution.

To this end, we focus on the spatial variation of $|v|$, since the
nonlinear term changes only the phase.
The factor $\Im(\bar{v}k)$ in $B(t)$ already appears in the identity
for $\rho_t$, while the other factor $\Re(\bar{v}k)$ appears in
\[
   \frac12\rho_{yy}=|h|^{2}+\Re(\bar{v}k).
\]
These two identities suggest a correction whose time derivative contains
the product $\rho_{yy}\rho_t$. Set
\[
   A=\frac{1}{\sigma+1}\partial_{y}(r^{\sigma+1})
   =\frac12 r^{\sigma-1}\rho_y,\qquad
   \norm{A}_{2}^{2}=\frac14\int_{\R}r^{2\sigma-2}\rho_y^2\,dy.
\]
Since the weight $r^{2\sigma-2}$ is singular at zeros of $v$ for $\sigma<1$,
we proceed formally here and justify the calculation by regularization
in Lemma~\ref{lem:variation}.
When the time derivative falls on $\rho_y^2$, integration by parts in $y$
produces the term
\[
   -\frac12\int_{\R}r^{2\sigma-2}\rho_{yy}\rho_t\,dy
   =t^{-2}\int_{\R}r^{2\sigma-2}
   \bigl(|h|^2+\Re(\bar{v}k)\bigr)\Im(\bar{v}k)\,dy.
\]
The quadratic term in $k$ is precisely $+t^{-2}B(t)$.
We therefore introduce the \textit{modified energy}
\[
   Z(t)=\frac{1}{2}t^{\sigma-2}\norm{k(t)}_{2}^{2}
      +2\sigma\lambda\norm{A(t)}_{2}^{2}.
\]
With this choice of the coefficient $2\sigma\lambda$,
the two terms involving $B(t)$ cancel in $Z'(t)$
for either sign of $\lambda$.
The defocusing assumption $\lambda>0$ ensures that an upper
bound on $Z(t)$ controls both terms in $Z(t)$ separately.
In the focusing case $\lambda<0$, reversing the sign of the
correction to restore positivity would destroy this cancellation.
In Section~\ref{subsec:modified-energy}, we rewrite \eqref{eq:ray-nls}
in the time variable $\tau=\Lambda_\sigma(t)$ and explain how $Z$ is related to the second variation of the corresponding Hamiltonian.

\paragraph{Closing the energy estimate}
After this cancellation, each remaining nonlinear term in
$Z'(t)$ contains only one factor of $k$
(Proposition~\ref{prop:cancellation}).
The key spatial estimate in Lemma~\ref{lem:spatial-improvement}
allows us to retain a factor of $\norm{A}_2$, which $Z$
controls without a time weight. More precisely, we obtain
\[
   Z'(t)\lesssim t^{-2}\norm{A}_2
   \norm{h}_2^{(3\sigma-2)/2}
   \norm{k}_2^{(4-\sigma)/2}.
\]
Under the bootstrap assumption $Z(t)\le K^2\varepsilon^2$,
we have $\norm{A}_2\lesssim K\varepsilon$ and
$\norm{k(t)}_2\lesssim K\varepsilon t^{1-\sigma/2}$.
We also obtain a uniform bound on $\norm{v(t)}_\infty$
and the growth estimate
$\norm{h(t)}_2\le C_K\varepsilon t^{1-\sigma}$
(Lemmas~\ref{lem:amplitude} and~\ref{lem:first-derivative}).
Substituting these bounds, we obtain
\[
   Z'(t)\le C_K\varepsilon^{\sigma+2}
   t^{-1-\frac{\sigma(5\sigma-4)}{4}}.
\]
For $4/5<\sigma<1$, the right-hand side is integrable,
so a continuity argument yields $Z(t)\lesssim\varepsilon^2$
for small data (Proposition~\ref{prop:apriori}).
In particular, $\norm{k(t)}_2\lesssim\varepsilon t^{1-\sigma/2}$,
and hence $t^{-2}\norm{k(t)}_2$ is integrable at infinity.

\paragraph{Construction of the profile}
By Lemma~\ref{lem:amplitude}, the dispersive term controls the
variation of $r=|v|$.
Hence $r(t)$ converges in $L^2$ to some $r_\infty$, with
\[
   \norm{r(t)-r_\infty}_2
   \le\frac12\int_t^\infty s^{-2}\norm{k(s)}_2\,ds
   \lesssim\varepsilon t^{-\sigma/2}.
\]
We now freeze the phase coefficient at $r_\infty^{2\sigma}$
and set $b(t)=e^{i\lambda\Lambda_\sigma(t)r_\infty^{2\sigma}}v(t)$.
Differentiating $b(t)$ and using \eqref{eq:ray-nls}, we obtain
\[
   \norm{b_t(t)}_2\lesssim\varepsilon t^{-1-\sigma/2}
      +\varepsilon^{2\sigma+1}t^{-3\sigma/2}.
\]
The first term comes from dispersion
and the second from
the error in replacing $r^{2\sigma}$ by $r_\infty^{2\sigma}$.
Integrating in time, we obtain an $L^2$ limit $W$ of $b(t)$
with the rate in \eqref{eq:uas}.
Since $|b(t)|=r(t)$, we have $|W|=r_\infty$.
Given the bounds on $\norm{v}_\infty$ and $\norm{k}_2$,
this construction works for $2/3<\sigma<1$.
The restriction $\sigma>4/5$ enters in closing the
modified energy estimate.

\begin{remark}[Dimensions two and three]
In dimension $d$, factoring out the free decay $t^{-d/2}$ along rays
yields the nonlinear coefficient $\lambda t^{-d\sigma}$.
Since this coefficient is integrable at infinity if and only if
$d\sigma>1$, the long-range regime is $0<\sigma\le 1/d$.

For $d=2,3$, the powers in Theorem~\ref{thm:main} are therefore short-range.
In the subcritical long-range regime $0<\sigma<1/d$,
the nonlinearity $F(z)=|z|^{2\sigma}z$ is no longer $C^2$ at the origin.
Thus the chain rule used in \eqref{eq:power-second-derivative}
and in the derivation of the modified energy identity does not apply directly.
\end{remark}

\subsection{Related work}\label{sec:direct-literature}

\subsubsection{The subcritical initial value problem}\label{subsec:direct-hkn-data}

For $1/2<\sigma<1$ and either sign of $\lambda$, Hayashi, Kaikina
and Naumkin \cite{HKN99} proved modified
scattering in one dimension. They assume a polynomial lower bound on
the modulus of the datum $f=u(1)$ and small weighted analytic norms of
$f_{*}=e^{-ix^{2}/2}f$ and $f_{*}''$.
Their proof yields an $L^{2}$ error bound of $O(t^{1-2\sigma})$
\cite{HKN99}*{p.~104}, which is sharper than the bound in
\eqref{eq:uas} in the common range of exponents.
For $\lambda>0$ and $4/5<\sigma<1$, Theorem~\ref{thm:main} requires
only that $u_{0}$ be small in $\mathcal{F}H^{2}$.

For the one-dimensional defocusing equation with $0<\sigma<1$,
Carles, Carrapatoso and Hillairet \cite{CCH22} proved weak convergence
of the rescaled mass density for arbitrary nonzero
$H^{1}\cap\mathcal{F}H^{1}$ data. For the small data considered here,
\eqref{eq:uas} also identifies the asymptotic phase.
In dimensions $d\ge2$, Han \cite{Han24} proved
modified scattering for a range of subcritical powers and a class of nonvanishing initial data that includes arbitrarily large data.

\subsubsection{The subcritical final state problem}

In the final state problem one prescribes the asymptotic profile and
constructs a solution with that profile. The modified wave operator maps the
prescribed final state to the initial datum of the solution with the corresponding
phase-corrected asymptotics. Shen and Wu
\cite{SWsub} constructed modified wave operators
throughout $0<\sigma<1/d$ for a class of small, nonvanishing analytic
final profiles.

For the one-dimensional defocusing equation, Kawamoto and Mizutani
\cite{KM26} allow zeros of the prescribed profile and impose no size restriction.
Their result covers
$\mathcal{F}H^{2}$ final states for $6/7<\sigma<1$ and $\mathcal{F}H^{3}$
final states for $2/\sqrt{7}<\sigma<1$.
Their theorem does not establish that the range of their modified wave
operator contains a neighborhood of zero in $\mathcal{F}H^{2}$.

For the solutions constructed from nonzero final states in \cite{KM26},
the lower bound $\norm{J(t)u(t)}_{2}\gtrsim t^{1-\sigma}$ follows from
the leading phase and the weighted error estimate
\cite{KM26}*{(1.5), (1.8)}.
Proposition~\ref{prop:weight-growth} establishes this lower bound for
every nonzero $u_{0}\in\mathcal{F}H^{2}$ and $1/2<\sigma<1$, without
assuming modified scattering.

\subsubsection{The critical case}

For the one-dimensional cubic equation and $1/2<s\le1$, Hayashi and
Naumkin \cite{HN98} derived the logarithmic phase correction for small
$H^s\cap\mathcal{F}H^s$ data by studying the Fourier profile.
Their long-time argument can be combined with local
well-posedness in $\mathcal{F}H^s$ to remove the
initial $H^s$ assumption.
In their subsequent work \cite{HN06}, they treated
small $\mathcal{F}H^s$ data.
Lindblad and Soffer \cite{LS06} proved modified scattering for small,
smooth, compactly supported initial data by energy estimates for the
rescaled profile in the variable $y=x/t$.
Kato and Pusateri \cite{KP11} derived the logarithmic phase correction
in the framework of the space-time resonance method.
Ifrim and Tataru \cite{IT15} proved modified scattering for
small $\mathcal{F}H^{1}$ data using wave packets, and Deift and Zhou
\cite{DZ03} obtained the asymptotics for arbitrary
$\mathcal{F}H^{1}$ data in the defocusing case by inverse scattering.
For the cubic final state problem, Ozawa \cite{Ozawa91} constructed modified
wave operators for small Fourier amplitude, and Kawamoto and Mizutani
\cite{KMcubic} later used a modified energy to treat large final states
in the defocusing case.
For the critical power in dimensions $d=1,2$, Georgiev and Ozawa
\cite{GO25} obtained $L^{2}$ asymptotics for defocusing solutions with
$u_{0}\in\mathcal{F}H^{1}$ and $\norm{u(t)}_{\infty}\lesssim t^{-d/2}$.
They defined the phase correction by integrating the nonlinear
coefficient along each ray.

\subsection{Notation}
We write $F(z)=|z|^{2\sigma}z$ for the nonlinearity.
For any $p \ge 1$, $L^p = L^{p}(\R)$ denotes the usual Lebesgue space on $\R$ equipped
with the norm $\norm{\, \cdot\, }_{p} \coloneqq \norm{\, \cdot\,}_{L^{p}}$.
$\mathcal{F}[u] = \widehat{u}$ is the usual unitary Fourier transform of a function $u$ on $\R$.
For $s \ge 0$, $H^{s} = H^{s}(\R)$ denotes
the standard Sobolev space on $\R$ with the norm $\norm{f}_{H^{s}} \coloneqq \norm{f}_{L^2} + \norm{|\nabla|^{s} f}_{L^{2}}$.
We write $A \lesssim B$ if $A \le CB$ for some constant $C>0$, which may change from line to line.

\medskip
This paper is organized as follows.
In Section~\ref{sec:weighted} we prove global existence for data in
$\mathcal{F}H^{2}$ and construct the modified energy from the second
variation of the Hamiltonian.
Section~\ref{sec:direct-energy} identifies the cancellation in the modified
energy and gives an estimate for $\norm{v_{y}(t)}_{2}$.
In Section~\ref{sec:bootstrap} we estimate the remaining nonlinear terms
in $Z'(t)$ and obtain a uniform $L^{\infty}$ bound for $v$ to close the
energy estimate for small data.
In Section~\ref{sec:direct-scatter} we construct the asymptotic profile for
small data and prove the lower bounds for data of arbitrary size.

\section{Weighted solutions and the modified energy}\label{sec:weighted}
\subsection{\texorpdfstring{The equation for $v$ and the weighted norms of $u$}{The equation for v and the weighted norms of u}}
For $t>0$, define $v$ by
\begin{equation}\label{eq:ray-transform}
u(t,ty)=(it)^{-\frac{1}{2}} e^{\frac{ity^{2}}{2}}v\! \left(t, y\right).
\end{equation}
Equivalently, $u(t)= \mathcal{M}(t)\mathcal{D}(t)v(t)$, where
\[
   \mathcal{M}(t)f(x)=e^{\frac{ix^{2}}{2t}}f(x)\quad(t\ne0),\qquad
   \mathcal{D}(t)f(x)=(it)^{-\frac{1}{2}}f\!\left(\frac{x}{t}\right)\quad(t>0).
\]
Here $(it)^{-1/2}=e^{-i\pi/4}t^{-1/2}$ for $t>0$.
Using \eqref{eq:ray-transform}, we transform the equation
\eqref{eq:nls} into \eqref{eq:ray-nls}, that is,
\begin{equation*}
   i\partial_{t}v+\frac{1}{2t^{2}}\partial_{y}^{2}v
   =\lambda t^{-\sigma}|v|^{2\sigma}v.
\end{equation*}
Since $y=x/t$ is singular at $t=0$, we work with
\eqref{eq:nls} up to $t=1$.
In the variable $y=x/t$, the operator $J(t)$ acts on $v$
as $i\partial_{y}$. Indeed,
\[
   (J(t)u)(t, ty) = (it)^{-\frac{1}{2}} e^{\frac{it y^{2}}{2}} i v_{y}(t, y).
\]
Hence, for $t>0$, direct calculation gives
\begin{equation}\label{eq:ray-norms}
   \norm{u}_{2}=\norm{v}_{2},\quad
   t^{\frac{1}{2}}\norm{u}_{\infty}=\norm{v}_{\infty},\quad
   \norm{J(t)u}_{2}=\norm{v_{y}}_{2},\quad
   \norm{J^{2}(t)u}_{2}=\norm{v_{yy}}_{2}.
\end{equation}

\subsection{Propagation of the second weight}
For the long-time estimates in Proposition~\ref{prop:apriori}, we need
to bound $\norm{v(1)}_{H^{2}}$ in terms of $\norm{u_{0}}_{\mathcal{F}H^{2}}$.
Starting from $J(0)^{2}u_{0}=x^{2}u_{0}$, we estimate $\norm{J(t)^{2}u(t)}_{2}$ on $[0,1]$ for either sign of $\lambda$.
Mass conservation and \eqref{eq:ray-norms} then give the desired $H^{2}$ bound.

\begin{lemma}[Global $\mathcal{F}H^{2}$-solutions]\label{lem:physical}
Let $1/2<\sigma<1$ and $\lambda\in\R$.
For any $u_{0}\in\mathcal{F}H^{2}$, \eqref{eq:nls} admits a unique global solution
$u\in C(\R;L^{2})$ with $U(-\cdot)u(\cdot)\in C(\R;\mathcal{F}H^{2})$.
Moreover, $\norm{u(t)}_{2}=\norm{u_{0}}_{2}$ for all $t\in\R$.
For any $M>0$, there exists $C_{M}>0$ such that, if $\norm{u_{0}}_{2}\le M$,
\[
   \sup_{0\le t\le1} \sum_{k=0}^{2}\norm{J(t)^{k}u(t)}_{2}\le C_{M}\norm{u_{0}}_{\mathcal{F}H^{2}}.
\]
\end{lemma}

\begin{proof}
We sketch the standard proof for completeness.
Let us introduce the complete metric space
\begin{align*}
   X_{T} \coloneqq{}& \set{u \in C([0, T] ; L^{2}) \cap L^{q_{0}}(0, T; L^{r_{0}}) \given
   \begin{aligned}
      &\norm{u}_{X_{T}} \le 2 C_{0} \norm{u_{0}}_{2},\\
      &\norm{J(\cdot)^{2}u}_{X_{T}} \le 2 C_{0} \norm{x^{2} u_{0}}_{2}
   \end{aligned}
   }, \\[4pt]
   \norm{ u}_{X_{T}} \coloneqq{}& \norm{ u}_{L^{ \infty}(0, T; L^{2})} + \norm{ u}_{L^{q_{0}}(0, T; L^{r_{0}})},
   \quad d(u, v) \coloneqq \norm{u-v}_{X_{T}},
\end{align*}
where $r_{0} = 2 \sigma+2$, $2/q_{0} = 1/2 - 1/r_{0}$ and $C_{0}>0$ is a constant arising from the homogeneous Strichartz estimate.
For the Strichartz estimates used in this proof, see, e.g., \cites{S77,GV85,Y87,KT}.
In what follows, we simply write $L^{q}(0, T; L^{r})$ as $L^{q}_{T}L^{r}$.
Suppose $u_n\in X_T$ and $u_n\to u$ in $C([0,T];L^2)\cap L^{q_0}_T L^{r_0}$.
Then $J(\cdot)^2u_n\to J(\cdot)^2u$ in the sense of distributions.
The defining bounds pass to the limit by weak and
weak-star lower semicontinuity.
Thus $u\in X_T$, and $X_T$ is complete.
For $u \in X_{T}$, define the Duhamel map
\[
   (\Phi (u))(t)=U(t)u_{0}- i \lambda\int_{0}^{t} U(t-s)F(u(s))\,ds.
\]
H\"older's inequality and Strichartz estimates give
\begin{equation}
   \begin{aligned}
   \norm{\Phi(u)}_{X_{T}} &\le C_{0} \norm{u_{0}}_{2} + C \norm{F(u)}_{L^{q_{0}'}_{T} L^{r_{0}'}} \\
   &\le C_{0} \norm{u_{0}}_{2} + C_{1} T^{1-\frac{\sigma}{2}} \norm{u}_{L^{q_{0}}_{T} L^{r_{0}}}^{2\sigma+1}
   \le C_{0} \norm{u_{0}}_{2} + C_{1} T^{1-\frac{\sigma}{2}} (2 C_{0} \norm{u_{0}}_{2})^{2\sigma+1}.
   \end{aligned}
   \label{eq:duhamel-map}
\end{equation}
For $0<t<T$, set $w(t)=\mathcal{M}(-t)u(t)$.
Since $u,J(\cdot)^2u\in L^{q_0}_T L^{r_0}$ and
$w_{xx}=-t^{-2}\mathcal{M}(-t)J(t)^2u$, we have
\[
   w\in L^{q_0}_{\mathrm{loc}}((0,T);W^{2,r_0}).
\]
Then the gauge-invariance of the nonlinearity implies
\[
   J(t)^{2} F(u) = -t^{2}  \mathcal{M}(t) \partial_{x}^{2} F(w).
\]
For $1/2<\sigma\le1$, the chain rule and an interpolation inequality give
\begin{equation*}
\norm{\partial_{x}^{2} F(w)}_{L^{r_{0}'}}
   \le C \norm{w}_{r_{0}}^{2\sigma}\norm{w_{xx}}_{r_{0}}
   +C\norm{w}_{r_{0}}^{2\sigma-1}\norm{w_{x}}_{r_{0}}^{2}
   \le C\norm{w}_{r_{0}}^{2\sigma}\norm{w_{xx}}_{r_{0}}.
\end{equation*}
Using $J(t)^2U(t-s)=U(t-s)J(s)^2$ in the Duhamel integral
and arguing as in \eqref{eq:duhamel-map}, we obtain
\begin{align*}
   \norm{J(t)^{2}\Phi(u)}_{X_{T}} &\le C_{0} \norm{x^{2} u_{0}}_{2} + C \norm{J(t)^{2}F(u)}_{L^{q_{0}'}_{T} L^{r_{0}'}} \\
   &\le C_{0} \norm{x^{2} u_{0}}_{2} + C T^{1-\frac{\sigma}{2}} \norm{u}_{L^{q_{0}}_{T} L^{r_{0}}}^{2\sigma} \norm{J^{2}(\cdot)u}_{L^{q_{0}}_{T} L^{r_{0}}} \\
   &\le C_{0} \norm{x^{2} u_{0}}_{2} + C_{2} T^{1-\frac{\sigma}{2}} (2 C_{0} \norm{u_{0}}_{2})^{2\sigma} \cdot 2 C_{0} \norm{x^{2} u_{0}}_{2}.
\end{align*}
Choose $T>0$ sufficiently small such that
\begin{align*}
   C_{1} T^{1-\frac{\sigma}{2}} (2 C_{0} \norm{u_{0}}_{2})^{2\sigma} \le \frac{1}{2}, \qquad
   C_{2} T^{1-\frac{\sigma}{2}} (2 C_{0} \norm{u_{0}}_{2})^{2\sigma} \le \frac{1}{2}.
\end{align*}
The preceding estimates give
$\Phi(X_T)\subset X_T$. For $u,v\in X_T$, the pointwise bound
$|F(u)-F(v)|\lesssim(|u|^{2\sigma}+|v|^{2\sigma})|u-v|$
and the same Strichartz estimate yield
\[
   d(\Phi(u),\Phi(v))
   \le CT^{1-\sigma/2}(2C_0\norm{u_0}_2)^{2\sigma}d(u,v).
\]
Decreasing $T$ if necessary, we obtain a contraction on $X_T$.
Thus $\Phi$ has a unique fixed point in $X_T$.
By the dual Strichartz estimate,
$U(-\cdot)J(\cdot)^{2}u\in C([0,T];L^{2})$.
The strong continuity of $U(t)$ then implies that
$J(\cdot)^{2}u\in C([0,T];L^{2})$.

Approximate $u_{0}$ and $\lambda F(u)$ independently by smooth, compactly
supported functions in $L^{2}$ and $L^{q_{0}'}_{T}L^{r_{0}'}$, respectively.
By Strichartz estimates, the corresponding solutions of the inhomogeneous
linear Schr\"odinger equation converge to $u$ in
$C([0,T];L^{2})\cap L^{q_{0}}_{T}L^{r_{0}}$.
For each approximate solution, integration by parts gives the first equality
below with the corresponding smooth data. Passing to the limit,
we obtain
\[
   \norm{u(t)}_{2}^{2}-\norm{u_{0}}_{2}^{2}
   =2\Im\int_{0}^{t}\int_{\R}\lambda F(u)\overline{u}\,dx\,ds=0,
\]
which implies $\norm{u(t)}_{2}=\norm{u_{0}}_{2}$ for all $t\in[0,T]$.
At time $a$, we restart the argument with $U(t-a)u(a)$ as the free
term and $\norm{J(a)^2u(a)}_2$ in place of $\norm{x^2u_0}_2$.
By mass conservation, the interval length depends only on $\norm{u_0}_2$,
so iteration in both time directions gives the global solution.
Let us prove the uniqueness of the solution in the stated class.
By the dispersive estimate,
\[
   \norm{u(t)}_{\infty}\lesssim |t|^{-1/2}\norm{U(-t)u(t)}_{\mathcal{F}H^{2}}.
\]
Since $\sigma<1$, we have $\norm{u(\cdot)}_{\infty}^{2\sigma}\in L^{1}_{\mathrm{loc}}(\R)$.
Let $u$ and $\widetilde{u}$ be two solutions in the stated class with the
same initial datum. We estimate $u-\widetilde{u}$ in $L^{2}$ using
Duhamel's formula and the pointwise bound for $F(u)-F(\widetilde{u})$ above.
Gronwall's inequality then implies $u=\widetilde{u}$.

For $\norm{u_{0}}_{2}\le M$, we may choose $T=T(M)$ so that, for any interval $I$ of length at most $T$ and any $a\in I$,
\begin{equation}\label{eq:physical-unit-weight}
   \sup_{t\in I}\norm{J(t)^{2}u(t)}_{2}
   \le (1+CT^{1-\sigma/2}M^{2\sigma})\norm{J(a)^{2}u(a)}_{2}
   \le 2\norm{J(a)^{2}u(a)}_{2}
\end{equation}
by the unitarity of $U(t-a)$ and the above estimate for the Duhamel term.
Choose $n\in\N$ such that $nT\ge1$.
Then we have
\[
   \sup_{0\le t\le1} \sum_{k=0}^{2}\norm{J(t)^{k}u(t)}_{2}
   \le C 2^{n} \norm{u_{0}}_{\mathcal{F}H^{2}}
\]
by iterating \eqref{eq:physical-unit-weight} and using mass conservation and
$\norm{J(t)u(t)}_{2}^{2}\le\norm{u(t)}_{2}\norm{J(t)^{2}u(t)}_{2}$.
\end{proof}

\begin{corollary}[Regularity of the transformed solution]\label{cor:physical}
Let $u$ be the solution in Lemma~\ref{lem:physical}.
Then $v$, defined by \eqref{eq:ray-transform}, solves \eqref{eq:ray-nls} and satisfies
\begin{align*}
   &v \in C([1,\infty);H^{2}) \cap C^{1}([1,\infty);L^{2}), \\
   &v(1,y)=e^{\frac{i\pi}{4}}e^{-\frac{iy^{2}}{2}}u(1,y).
\end{align*}
If $\norm{u_{0}}_{2}\le M$, then
$\norm{v(1)}_{H^{2}}\le C_{M}\norm{u_{0}}_{\mathcal{F}H^{2}}$.
\end{corollary}

\begin{proof}
The formula for $v(1)$ and the estimate of its $H^{2}$ norm follow from \eqref{eq:ray-transform}, \eqref{eq:ray-norms}
and Lemma~\ref{lem:physical}.
Since $J(t)^{k}u(t)=U(t)x^{k}U(-t)u(t)$,
Lemma~\ref{lem:physical} and the strong continuity of $U(t)$ imply that
$J(t)^{k}u(t)\in C(\R;L^{2})$ for $k=0,1,2$.
We also have
\[
   i^{k}\partial_{y}^{k}v(t)=\mathcal{D}(t)^{-1} \mathcal{M}(t)^{-1}J(t)^{k}u(t).
\]
Thus the strong continuity of $\mathcal{D}(t)^{-1}$ and $ \mathcal{M}(t)^{-1}$ on $L^{2}$
gives $v\in C([1,\infty);H^{2})$.
By \eqref{eq:ray-nls},
\[
   \partial_{t}v
   =\frac{i}{2t^{2}}v_{yy}
   -i\lambda t^{-\sigma}|v|^{2\sigma}v
\]
holds in the sense of distributions.
The right-hand side belongs to $C([1,\infty);L^{2})$
by Sobolev embedding. Hence $v\in C^{1}([1,\infty);L^{2})$.
\end{proof}

Let $1<T<\infty$. A function $v$ is called a solution of \eqref{eq:ray-nls}
on $[1,T]$ if $v\in C([1,T];H^2)\cap C^1([1,T];L^2)$
and \eqref{eq:ray-nls} holds in $L^2$ for every $t\in[1,T]$.

\subsection{Construction of the modified energy}\label{subsec:modified-energy}

For $v\in H^{2}(\R)$, set
\begin{equation}\label{eq:amplitude-slope}
   \begin{aligned}
      &h=v_{y},\qquad k=v_{yy},\qquad r=|v|,\\[2pt]
      &A=\frac{1}{\sigma+1}\partial_{y}(r^{\sigma+1})
      =\begin{cases}
         r^{\sigma-1}\Re(\bar{v} h),&r>0,\\
         0,&r=0.
      \end{cases}
   \end{aligned}
\end{equation}
The second equality for $A$ follows from the chain rule, since
$v\in H^{2}(\R)\subset C^{1}(\R)$ and the real differential of
$z\mapsto |z|^{\sigma+1}$ vanishes at the origin.
For $r>0$, we have $A=r^{\sigma}r_{y}$.
Thus $A$ measures only the spatial variation of the modulus of $v$.
Since $|A|\le r^{\sigma}|h|$, we have $A\in L^{2}$.

We now assume $1/2<\sigma<1$ and let $v$ be a solution of
\eqref{eq:ray-nls} on $[1,T]$.
To motivate the modified energy, we introduce the time variable
$\tau=\Lambda_\sigma(t)$ appearing in the phase correction.
Writing $t=t(\tau)$ for the inverse function, we set
\[
   \widetilde v(\tau,y)=v(t(\tau),y).
\]
Since $dt/d\tau=t^\sigma$, equation \eqref{eq:ray-nls} becomes
\[
   i\widetilde v_\tau=-\frac12t^{\sigma-2}\widetilde v_{yy}
   +\lambda|\widetilde v|^{2\sigma}\widetilde v.
\]
The time-dependent Hamiltonian for this equation is
\begin{equation}\label{eq:hamiltonian}
   \mathcal{E}_t(w)=\frac12t^{\sigma-2}\norm{w_y}_2^2
   +\frac{\lambda}{1+\sigma}\norm{w}_{2+2\sigma}^{2+2\sigma},
   \qquad w\in H^1(\R).
\end{equation}
In computing the variations, we fix $t$ and write
$v=v(t,\cdot)=\widetilde v(\tau,\cdot)$.
Since the equation for $\widetilde v$ is generated by the first variation
of $\mathcal{E}_t$, its linearization involves the second variation.
We therefore consider the second variation of $\mathcal{E}_t$ at $v$
in the direction $h=v_y$, which satisfies the linearized equation
\eqref{eq:linearized-h}.
For $\eta\in\R$, we have
\[
   \frac12\frac{d}{d\eta}\mathcal{E}_t(v+\eta h)
   =\frac12t^{\sigma-2}\Re\int_{\R}\bar k(h+\eta k)\,dy
   +\lambda\Re\int_{\R}\bar h F(v+\eta h)\,dy.
\]
Since $h=v_y$, the chain rule and \eqref{eq:amplitude-slope} yield
\[
   \left.\frac{d}{d\eta}F(v+\eta h)\right|_{\eta=0}
   =\partial_y F(v)=r^{2\sigma}h+2\sigma r^{\sigma-1}Av.
\]
Here $r^{\sigma-1}A$ extends continuously to zero at $r=0$, since
$|r^{\sigma-1}A|\le r^{2\sigma-1}|h|$ for $r>0$ and $2\sigma>1$.
Differentiating the first variation once more, we obtain
\begin{align*}
   \left.\frac12\frac{d^2}{d\eta^2}\mathcal{E}_t(v+\eta h)\right|_{\eta=0}
   &=\frac12t^{\sigma-2}\norm{k}_2^2
     +\lambda\Re\int_{\R}\bar h\,\partial_y F(v)\,dy\\*
   &=\frac12t^{\sigma-2}\norm{k}_2^2
   +\lambda\norm{r^\sigma h}_2^2+2\sigma\lambda\norm{A}_2^2.
\end{align*}
The term $\lambda\norm{r^\sigma h}_2^2$ can grow with the phase gradient.
Indeed, for the ODE solution $z$ in Section~1 with a smooth, compactly
supported profile $W$, we have
\[
   z_y=e^{-i\lambda\tau|W|^{2\sigma}}
   \left(W_y-i\lambda\tau W\partial_y(|W|^{2\sigma})\right).
\]
Thus $\norm{|z|^\sigma z_y}_2$ can grow linearly in $\tau$, whereas
$\partial_y(|z|^{\sigma+1})=\partial_y(|W|^{\sigma+1})$ is independent of time.

We therefore omit $\lambda\norm{r^\sigma h}_2^2$ from half the second
variation.
The energy correction $I$ and the modified energy $Z$ are defined by
\begin{equation}\label{eq:modified-energy}
   \begin{aligned}
      I(t)&=\norm{A(t)}_2^2,\\
      Z(t)&=\frac12t^{\sigma-2}\norm{k(t)}_2^2+2\sigma\lambda I(t)
      =\left.\frac12\frac{d^2}{d\eta^2}\mathcal{E}_t(v+\eta h)\right|_{\eta=0}
      -\lambda\norm{r^\sigma h}_2^2.
   \end{aligned}
\end{equation}

The omitted term is not needed for the cancellation of the terms involving
$B(t)$ described in Section~\ref{subsec:outline}.
To see this, consider the corresponding term
$r^{2\sigma}h$ in the linearized equation \eqref{eq:linearized-h}.
Since $2\sigma>1$, the map $z\mapsto |z|^{2\sigma}$ is $C^1$ even at the
origin. By \eqref{eq:amplitude-slope} and the product rule,
\[
   \partial_y(r^{2\sigma}h)=r^{2\sigma}k+2\sigma r^{\sigma-1}Ah.
\]
Since $r^{2\sigma}|k|^2$ is real, we have
\[
   \Im\bigl(\bar k\,\partial_y(r^{2\sigma}h)\bigr)
   =2\sigma r^{\sigma-1}A\Im(\bar k h).
\]
Thus the contribution of $r^{2\sigma}h$ to the time derivative of
$\frac12t^{\sigma-2}\norm{k}_2^2$ is linear in $k$.
The only nonlinear contribution quadratic in $k$ comes from
differentiating $\Re(\bar v h)$ in the second term of
\eqref{eq:linearized-h}.
As shown in Proposition~\ref{prop:cancellation}, the derivative
of $2\sigma\lambda I(t)$ cancels the resulting term
$-2\sigma\lambda t^{-2}B(t)$.

To compare $Z$ with the modified energy of Kawamoto and Mizutani
\cite{KM26}*{(1.19)}, we use their time variable $s=1/t$ and write
\[
   \mathcal{Q}_{s}[w,f]
   =\frac{1}{4}\norm{f_{y}}_{2}^{2}
   +\sigma\lambda s^{\sigma-2}
   \norm{|w|^{\sigma-1}\Re(\bar{w}f)}_{2}^{2}.
\]
The second term measures the radial component $\Re(\bar{w}f)/|w|$
of $f$ with weight $|w|^{\sigma}$, with the weighted component set
to zero at $w=0$.
For a perturbation $f$ of their prescribed asymptotic profile
$v_{\mathrm p}$, whose modulus is independent of $s$,
the square of their modified energy is
\[
   \mathcal{Q}_s[v_{\mathrm p}(s),f]
   +s^{-\sigma+\delta}\norm{f}_2^2,
\]
where $\delta>0$ is sufficiently small and the second summand
is an auxiliary $L^2$ term.
The factor $s^\delta$ allows them to compensate for the size of
the prescribed profile by taking $s$ sufficiently small
(see \cite{KM26}*{(2.25)}).

In the convention of \cites{TY84, KM26}, the pseudo-conformal transform of $u$ is $V(s,y)=\overline{v(1/s,y)}$.
In these variables, \eqref{eq:linearized-h} shows that $f=V_{y}$ satisfies the linearized equation
around $V$,
\begin{equation}\label{eq:linearized-Vy}
   if_{s}+\frac{1}{2}f_{yy}
   =\lambda s^{\sigma-2}\bigl(
      |V|^{2\sigma}f
      +2\sigma|V|^{2\sigma-2}\Re(\bar{V}f)V
   \bigr),
\end{equation}
with the second term in parentheses set to zero at $V=0$.
Equation~\eqref{eq:linearized-Vy} has the same form as the homogeneous
linearized equation in \cite{KM26}*{(2.20)}, with the solution $V$ in
place of the prescribed profile $v_{\mathrm p}$.
Since $|V|^{\sigma-1}\Re(\bar V V_y)=A(t)$, we obtain
\[
   2s^{2-\sigma}\mathcal{Q}_{s}[V,V_{y}]
   =\frac{1}{2}t^{\sigma-2}\norm{v_{yy}(t)}_{2}^{2}
   +2\sigma\lambda\norm{A(t)}_{2}^{2}
   =Z(t).
\]

Kawamoto and Mizutani propagate their energy bound forward in $s$
\cite{KM26}*{Proposition~2.3}, whereas we estimate $Z(1/s)$
as $s\downarrow0$.
We omit the auxiliary $L^2$ term since we can estimate
$\norm{V_y(s)}_2=\norm{v_y(t)}_2$ directly from the equation for
$v_y$ (see Lemma~\ref{lem:first-derivative}).

\section{The modified energy identity}\label{sec:direct-energy}

Throughout this section,
fix $1<T<\infty$, $1/2<\sigma<1$ and $\lambda>0$.
We impose no smallness assumption on $v(1)$.

\subsection{Evolution of the density and the energy correction}
Let $v$ be a solution to \eqref{eq:ray-nls} on $[1,T]$.
To differentiate the energy correction $I(t)$ in \eqref{eq:modified-energy},
we work with the mass density $\rho=|v|^{2}$.
This allows us to avoid differentiating $r=|v|$ at zeros of $v$. Set
\begin{equation}\label{eq:rho-RQ}
   \rho=r^{2},\qquad R=\Re(\bar{v} h),\qquad Q=\Im(\bar{v} k).
\end{equation}
Since $H^{2}(\R)$ is an algebra, $\rho\in C([1,T];H^{2})$.
Moreover, $v\in C([1,T];L^{\infty})\cap C^{1}([1,T];L^{2})$, so the
product rule gives $\rho\in C^{1}([1,T];L^{2})$ and $\rho_{t}=2\Re(\bar{v}v_{t})$.
The nonlinear term $-i\lambda t^{-\sigma}\rho^{\sigma}v$ in $v_{t}$
makes no contribution to this real part.
Thus, by the product rule and \eqref{eq:ray-nls}, we have
\begin{equation}\label{eq:density}
   \rho_{y}=2R,\qquad \rho_{t}=-t^{-2}Q
\end{equation}
in $L^{2}$ for each $t\in[1,T]$.
Differentiating $\bar{v}h$ in $y$ also gives
\[
   R_{y}=|h|^{2}+\Re(\bar{v} k),\qquad Q=\partial_{y}\Im(\bar{v} h).
\]
For $r>0$, we may write $v=re^{i\theta}$ locally.
Then $\Im(\bar{v}h)=\rho\theta_{y}$ is the product of the density and
the phase gradient, and $Q=\partial_{y}(\rho\theta_{y})$.

In what follows, any product containing a negative power of $r$ or $\rho$
is taken to be zero on $\{v=0\}$.
By \eqref{eq:amplitude-slope}, \eqref{eq:modified-energy} and \eqref{eq:rho-RQ},
\[
   A=r^{\sigma-1}R,\qquad I(t)=\int_{\R}\rho^{\sigma-1}R^{2}\,dy.
\]
In the following lemma, we use \eqref{eq:density} to differentiate this
expression in time.

\begin{lemma}[Derivative of the correction]\label{lem:variation}
Let $v$ be a solution to \eqref{eq:ray-nls} on $[1,T]$.
Then $I\in C^{1}([1,T])$, and for any $t\in[1,T]$,
\begin{equation}\label{eq:direct-I}
   I'(t)=t^{-2}\int_{\R}
   \bigl((\sigma-1)\rho^{\sigma-2}R^{2}Q+\rho^{\sigma-1}R_{y}Q\bigr)\,dy.
\end{equation}
\end{lemma}

\begin{proof}
There are two difficulties in differentiating $\rho^{\sigma-1}R^{2}$.
The weight is singular at $\rho=0$, and $R_{t}=\partial_{y}\rho_{t}/2$ is
controlled only in $H^{-1}$.
Fix $\eta>0$. Set $b=\rho+\eta$ and
\[
 I_{\eta}(t)=\int_{\R} b^{\sigma-1}R^{2}\,dy .
\]
Since $R=b_{y}/2$, we define
\[
   g_{\eta}=G_{\eta}(\rho),\qquad
   G_{\eta}(x)=\frac{(x+\eta)^{\frac{\sigma+1}{2}}-\eta^{\frac{\sigma+1}{2}}}{\sigma+1}
\]
for $x \ge 0$.
Here $G_{\eta}(0)=0$.
Smoothness of $G_{\eta}$ and the spatial chain rule give $g_{\eta}\in C([1,T];H^{2})$ and
\[
   \partial_{y} g_{\eta} = \frac{1}{2} b^{\frac{\sigma-1}{2}}\rho_{y}=b^{\frac{\sigma-1}{2}}R,
   \qquad I_{\eta}(t)=\norm{\partial_{y} g_{\eta}(t)}_{2}^{2} .
\]
Since $G_{\eta}''$ is bounded on
$[0,\infty)$,
for $t,t+\tau\in[1,T]$ and $\tau\ne0$,
Taylor's formula yields
\begin{align*}
   &\left\|\frac{g_{\eta}(t+\tau) - g_{\eta}(t)}{\tau}
   -G_{\eta}'(\rho(t))\frac{\rho(t+\tau) - \rho(t)}{\tau}\right\|_{2} \\
   \le{}& C_{\eta}\norm{\rho(t+\tau) - \rho(t)}_{\infty}
   \left\|\frac{\rho(t+\tau) - \rho(t)}{\tau}\right\|_{2}.
\end{align*}
As $\tau\to0$, $\rho(t+\tau) - \rho(t) \to 0$ in $L^{\infty}$ and
$(\rho(t+\tau) - \rho(t))/\tau \to \rho_{t}(t)$ in $L^{2}$.
Hence $g_{\eta}$ is continuously differentiable in $L^{2}$.
By \eqref{eq:density},
\begin{equation*}
   \partial_{t} g_{\eta} = G_{\eta}'(\rho)\rho_{t}=-\frac{1}{2t^{2}}b^{\frac{\sigma-1}{2}}Q, \qquad
   \partial_{y}^{2} g_{\eta} = (\sigma-1)b^{\frac{\sigma-3}{2}}R^{2}+b^{\frac{\sigma-1}{2}}R_{y}.
\end{equation*}
Factoring the difference of the two squared norms and integrating by
parts in $y$ gives
\[
   \frac{I_{\eta}(t+\tau)-I_{\eta}(t)}{\tau}
   =-\int_{\R}\bigl(\partial_{y}^{2} g_{\eta}(t+\tau)+\partial_{y}^{2} g_{\eta}(t)\bigr)
   \frac{g_{\eta}(t+\tau) - g_{\eta}(t)}{\tau}\,dy .
\]
Here $g_{\eta}(t+\tau)$ and $g_{\eta}(t)$ both belong to $H^{2}$. The two
factors in the integral converge in $L^{2}$ to $2\partial_{y}^{2} g_{\eta}$ and
$\partial_{t} g_{\eta}$, respectively. Thus, letting $\tau\to0$, we obtain
\begin{equation*}
   I_{\eta}'(t) = -2\int_{\R}\partial_{y}^{2}g_{\eta}\cdot\partial_{t}g_{\eta}\,dy
   =t^{-2}\int_{\R}f_{\eta}\,dy,
\end{equation*}
where we set
\begin{align*}
   f_{\eta}&=(\sigma-1)b^{\sigma-2}R^{2}Q+b^{\sigma-1}R_{y}Q,\\
   f_{0}&=(\sigma-1)\rho^{\sigma-2}R^{2}Q+\rho^{\sigma-1}R_{y}Q.
\end{align*}
Here $f_{0}$ is the integrand in \eqref{eq:direct-I}.
The first expression for $I_{\eta}'(t)$ shows that $I_{\eta}'$ is continuous,
since $\partial_{y}^{2}g_{\eta}$ and $\partial_{t}g_{\eta}$ are continuous in $L^{2}$.

To derive \eqref{eq:direct-I}, we first let $\eta\downarrow0$ in
\[
   I_{\eta}(t)-I_{\eta}(1)=\int_{1}^{t}I_{\eta}'(s)\,ds
\]
and then differentiate the resulting identity with respect to $t$.
It suffices to show that
\[
   I_{\eta}(t)\longrightarrow I(t),\qquad
   I_{\eta}'(t)\longrightarrow t^{-2}\int_{\R}f_{0}(t,y)\,dy
\]
uniformly for $t\in[1,T]$ as $\eta\downarrow0$.
Recall that
\[
   I_{\eta}(t)=\int_{\R}b^{\sigma-1}R^{2}\,dy,\qquad
   I(t)=\int_{\R}A^{2}\,dy,\qquad
   A^{2}=\rho^{\sigma-1}R^{2}.
\]
For $\rho>0$ and $p\in\{1-\sigma,2-\sigma\}$, we have
\[
   0\le \rho^{-p}-b^{-p}
   =\rho^{-p}\left[1-\left(\frac{\rho}{b}\right)^{p}\right]
   \le \rho^{-p}\left[1-\left(\frac{\rho}{b}\right)^{2}\right]
   \le \frac{2\eta}{b}\rho^{-p}.
\]
Using $|R|\le r|h|$, $|Q|\le r|k|$ and $|R_{y}|\le |h|^{2}+r|k|$, we obtain
\begin{align*}
   0\le A^{2}-b^{\sigma-1}R^{2}
   &\le \frac{2\eta}{b}\rho^{\sigma}|h|^{2},\\
   |f_{\eta}-f_{0}|
   &\le C\frac{\eta}{b}\bigl(\rho^{\sigma-1/2}|h|^{2}|k|+\rho^{\sigma}|k|^{2}\bigr).
\end{align*}
Both estimates also hold almost everywhere on $\{r=0\}$,
where $A=R=Q=0$ and $f_{0}=0$ by convention.

For $0<\alpha<1$, we have $\eta\rho^{\alpha}/b\le\eta b^{\alpha-1}\le\eta^{\alpha}$.
Applying this bound with $\alpha=\sigma$ and $\alpha=\sigma-1/2$, we obtain
by H\"older's inequality
\begin{align*}
   0\le I(t)-I_{\eta}(t)&\le 2\eta^{\sigma}\norm{h}_{2}^{2},\\
   \norm{f_{\eta}-f_{0}}_{1}
   &\le C\bigl(\eta^{\sigma-1/2}\norm{h}_{4}^{2}\norm{k}_{2}
   +\eta^{\sigma}\norm{k}_{2}^{2}\bigr).
\end{align*}
Since $\sigma>1/2$ and $v\in C([1,T];H^{2})$, both bounds tend to zero
uniformly on $[1,T]$ as $\eta\downarrow0$.
Passing to the limit in the integral identity gives
\[
   I(t)-I(1)
   =\int_{1}^{t}s^{-2}\int_{\R}f_{0}(s,y)\,dy\,ds.
\]
The function $s\mapsto s^{-2}\int_{\R}f_{0}(s,y)\,dy$ is continuous
as the uniform limit of the continuous functions $I_{\eta}'$.
Differentiating with respect to $t$ now gives \eqref{eq:direct-I}.
\end{proof}

\subsection{Cancellation in the modified energy and a bound for
\texorpdfstring{$v_y$}{the first derivative}}

We now derive the upper bound for $Z'(t)$ used in the proof of
Proposition~\ref{prop:apriori}. Recall from \eqref{eq:modified-energy} that
\[
   Z(t) = \frac{1}{2}t^{\sigma-2}\norm{k(t)}_{2}^{2}
   +2\sigma\lambda\norm{A(t)}_{2}^{2},
\]
where $A$ is defined in \eqref{eq:amplitude-slope}.

By \eqref{eq:direct-I}, the derivative of $2\sigma\lambda\norm{A(t)}_{2}^{2}$ contains
$2\sigma\lambda t^{-2}\int_{\R}\rho^{\sigma-1}R_{y}Q\,dy$.
The same integral appears with the opposite sign when we differentiate
the first term in $Z(t)$.
Since $R_{y}=|h|^{2}+\Re(\bar{v}k)$ and $Q=\Im(\bar{v}k)$,
this cancellation eliminates the product
$\Re(\bar{v}k)\Im(\bar{v}k)$.
Each remaining nonlinear term contains only one factor of $k$,
through either $Q$ or
\[
   S\coloneqq\Im(\bar{h}k).
\]

\begin{proposition}[Modified energy identity]\label{prop:cancellation}
Let $v$ be a solution to \eqref{eq:ray-nls} on $[1,T]$. Then
$t \mapsto Z(t)$ belongs to $C^{1}([1,T])$, and for any $t\in[1,T]$,
\begin{equation} \label{eq:direct-identity}
   Z'(t)+\frac{2-\sigma}{2}t^{\sigma-3}\norm{k}_{2}^{2}
   =-2\sigma\lambda t^{-2}\int_{\R}
   \bigl(2\rho^{\sigma-1}RS+(\sigma-1)\rho^{\sigma-2}QR^{2}\bigr)\,dy,
\end{equation}
and
\begin{equation} \label{eq:direct-bound}
   Z'(t) \le Ct^{-2}\norm{k(t)}_{2}\norm{(r^{\sigma-1}Ah)(t)}_{2}.
\end{equation}
The constant $C$ in \eqref{eq:direct-bound} depends only on
$\sigma$ and $\lambda$.
\end{proposition}
\begin{proof}
We first justify differentiating $\norm{k(t)}_{2}^{2}$, where $k=v_{yy}$.
Applying $\partial_{y}^{2}$ to \eqref{eq:ray-nls} gives
\[
   ik_{t}+\frac{1}{2t^{2}}k_{yy}
   =\lambda t^{-\sigma}\partial_{y}^{2}F(v)
   \quad\text{in }H^{-2}.
\]
Since $k\in L^{2}$, we cannot directly pair $k_{yy}\in H^{-2}$ with $k$.
We therefore remove the free evolution from $v$ before taking two
spatial derivatives.

We first verify that $F(v)\in C([1,T];H^{2})$.
We write $DF$ and $D^{2}F$ for the first and second real differentials of $F$.
Since $2\sigma>1$, $F$ is $C^{2}$ and $DF(0)=D^{2}F(0)=0$.
By the chain rule,
\[
   \partial_{y}^{2}F(v)=DF(v)[k]+D^{2}F(v)[h,h].
\]
As in \eqref{eq:power-second-derivative}, homogeneity and H\"older's inequality give
\[
   \norm{F(v)}_{2}
   \le \norm{v}_{\infty}^{2\sigma}\norm{v}_{2},\qquad
   \norm{\partial_{y}^{2}F(v)}_{2}
   \lesssim \norm{v}_{\infty}^{2\sigma}\norm{k}_{2}
   +\norm{v}_{\infty}^{2\sigma-1}\norm{h}_{4}^{2}.
\]
Since $v\in C([1,T];H^{2})$, the chain rule above and Sobolev embedding
imply $F(v)\in C([1,T];H^{2})$.

The free propagator for \eqref{eq:ray-nls} is
\[
   U_{0}(t,s)=U\left(\frac{1}{s}-\frac{1}{t}\right).
\]
By the product rule in $L^{2}$ and \eqref{eq:ray-nls},
\[
   \frac{d}{dt}\bigl(U_{0}(1,t)v(t)\bigr)
   =U_{0}(1,t)\left(v_{t}-\frac{i}{2t^{2}}k\right)
   =-i\lambda t^{-\sigma}U_{0}(1,t)F(v(t)).
\]
By the strong continuity of $U_{0}$ on $H^{2}$, the right-hand side is
continuous in $H^{2}$. Integrating from $1$ to $t$ in $H^{2}$ shows that
$t\mapsto U_{0}(1,t)v(t)$ belongs to $C^{1}([1,T];H^{2})$.
Since $\partial_{y}^{2}\colon H^{2}\to L^{2}$ is bounded and commutes with
$U_{0}$, we obtain
\[
   \frac{d}{dt}\bigl(U_{0}(1,t)k(t)\bigr)
   =-i\lambda t^{-\sigma}U_{0}(1,t)\partial_{y}^{2}F(v(t))
   \quad\text{in }L^{2}.
\]
By the unitarity of $U_{0}(1,t)$, we may write
\[
   E(t)\coloneqq\frac{1}{2}\norm{k(t)}_{2}^{2}
   =\frac{1}{2}\norm{U_{0}(1,t)k(t)}_{2}^{2}.
\]
Differentiating the last expression gives
\[
   E'(t)=\lambda t^{-\sigma}\int_{\R}\Im\bigl(\bar{k}\,\partial_{y}^{2}F(v)\bigr)\,dy .
\]
Thus $E\in C^{1}([1,T])$. Since $I\in C^{1}([1,T])$ by
Lemma~\ref{lem:variation}, we have
$Z=t^{\sigma-2}E+2\sigma\lambda I\in C^{1}([1,T])$. Hence
\[
   Z'+(2-\sigma)t^{\sigma-3}E=t^{\sigma-2}E'+2\sigma\lambda I'.
\]

We now compare the two terms on the right.
For $\rho>0$, the product rule and $\rho_{y}=2R$ give
\begin{align*}
   \partial_{y}^{2}F(v)
   &=\rho^{\sigma}k+2(\rho^{\sigma})_{y}h+(\rho^{\sigma})_{yy}v\\
   &=\rho^{\sigma}k+4\sigma\rho^{\sigma-1}Rh
   +2\sigma\bigl(\rho^{\sigma-1}R_{y}+2(\sigma-1)\rho^{\sigma-2}R^{2}\bigr)v .
\end{align*}
On $\{v=0\}$, we have $\partial_{y}^{2}F(v)=0$ almost everywhere
since $DF(0)=D^{2}F(0)=0$.
The term $\rho^{\sigma}k$ makes no contribution to $E'$ since
$\rho^{\sigma}|k|^{2}$ is real. For the other two terms, we use
$\Im(\bar{k}h)=-S$ and $\Im(\bar{k}v)=-Q$.
All terms below are integrable in $y$. In particular,
$\rho^{\sigma-1}|Q\Re(\bar{v}k)|\le\rho^{\sigma}|k|^{2}\in L^{1}$.
Multiplying $E'$ by $t^{\sigma-2}$ gives the same time factor $t^{-2}$
as in \eqref{eq:direct-I}. Thus
\begin{align*}
   t^{\sigma-2}E'
   &=-2\sigma\lambda t^{-2}\int_{\R}
   \bigl(\rho^{\sigma-1}QR_{y}+2(\sigma-1)\rho^{\sigma-2}QR^{2}
   +2\rho^{\sigma-1}RS\bigr)\,dy,\\*
   2\sigma\lambda I'
   &=\phantom{-}2\sigma\lambda t^{-2}\int_{\R}
   \bigl(\rho^{\sigma-1}QR_{y}+\phantom{2}(\sigma-1)\rho^{\sigma-2}QR^{2}\bigr)\,dy .
\end{align*}
The terms containing $R_{y}$ cancel, eliminating the product
$\Im(\bar{v}k)\Re(\bar{v}k)$. The second line cancels half of the term
containing $QR^{2}$ in the first line. This proves \eqref{eq:direct-identity}.

To obtain \eqref{eq:direct-bound}, we factor out $\rho^{\sigma-1}R=r^{\sigma-1}A$.
For $\rho>0$, we have $|S|\le |h||k|$ and $|QR|\le\rho|h||k|$. Hence
\begin{align*}
   \bigl|2\rho^{\sigma-1}RS+(\sigma-1)\rho^{\sigma-2}QR^{2}\bigr|
   &=r^{\sigma-1}|A|\left|2S+(\sigma-1)\frac{QR}{\rho}\right|\\
   &\le (3-\sigma)|r^{\sigma-1}Ah|\,|k|.
\end{align*}
Since $|r^{\sigma-1}Ah|\le r^{2\sigma-1}|h|^{2}\in L^{2}$,
we obtain \eqref{eq:direct-bound} by applying Cauchy--Schwarz
in \eqref{eq:direct-identity} and dropping the nonnegative term
$(2-\sigma)t^{\sigma-3}E$.
\end{proof}

We next estimate the first derivative. Interpolating the bound
$\norm{v_{yy}(t)}_2\lesssim\varepsilon t^{1-\sigma/2}$ sought in
Proposition~\ref{prop:apriori} with mass conservation would give
$\norm{v_y(t)}_2\lesssim\varepsilon t^{(2-\sigma)/4}$.
The following lemma yields the smaller power $1-\sigma$ in the
range of that proposition.
\begin{lemma}[First derivative estimate]\label{lem:first-derivative}
Let $v$ be a solution to \eqref{eq:ray-nls} on $[1,T]$.
For all $t\in[1,T]$,
\begin{equation}\label{eq:first-bound}
   \norm{v_{y}(t)}_{2} \le \norm{v_{y}(1)}_{2} +2\sigma\lambda\int_{1}^{t}
   s^{-\sigma}\norm{v(s)}_{\infty}^{\sigma}\norm{A(s)}_{2}\,ds,
\end{equation}
where $A$ is defined by \eqref{eq:amplitude-slope}.
\end{lemma}

\begin{proof}
The proof of Proposition~\ref{prop:cancellation} gives
\[
   \frac{d}{dt}\bigl(U_0(1,t)v(t)\bigr)
   =-i\lambda t^{-\sigma}U_0(1,t)F(v(t))
\]
in $H^{2}$.
Since $\partial_y$ commutes with $U_0(1,t)$, applying $\partial_y$ and using unitarity, we obtain
\begin{align} \label{eq:first-derivative}
   \frac12 \frac{d}{dt} \norm{h(t)}_{2}^{2} =\lambda t^{-\sigma}
   \Im\int_{\R}\bar h\,\partial_yF(v)\,dy.
\end{align}
By the chain rule and \eqref{eq:amplitude-slope},
\[
   \partial_{y}F(v)=r^{2\sigma}h+2\sigma r^{\sigma-1}Av,\qquad
   |\Im(\bar{h}\,\partial_{y}F(v))|\le 2\sigma r^{\sigma}|A||h|.
\]
The formula also holds at zeros of $v$ since $DF(0)=0$.
By the Cauchy--Schwarz inequality, we obtain
\[
   \frac12 \frac{d}{dt} \norm{h(t)}_{2}^{2} \le 2\sigma\lambda t^{-\sigma}\norm{v}_{\infty}^{\sigma}\norm{A}_{2}\norm{h}_{2}.
\]
To include times when $\norm{h}_{2}=0$, take $\delta>0$. Since $\norm{h(t)}_{2}^{2} \in C^{1}([1,T])$,
\[
   \frac{d}{dt}\sqrt{\norm{h}_{2}^{2}+\delta}
   =\frac{\frac{d}{dt}\norm{h}_{2}^{2}}{2\sqrt{\norm{h}_{2}^{2}+\delta}}
   \le 2\sigma\lambda t^{-\sigma}\norm{v}_{\infty}^{\sigma}\norm{A}_{2}\frac{\norm{h}_{2}}{\sqrt{\norm{h}_{2}^{2}+\delta}}.
\]
The last factor is at most one. Integrating from $1$ to $t$ and letting
$\delta\downarrow0$ gives \eqref{eq:first-bound}.
\end{proof}

\section{A priori estimates for the transformed solution}\label{sec:bootstrap}
To bound $Z$ uniformly in time, we need a spatial estimate for the
right side of \eqref{eq:direct-bound} and a bound on $\norm{v}_{\infty}$
in \eqref{eq:first-bound}. We prove both estimates before imposing
the smallness assumption in Proposition~\ref{prop:apriori}.

\subsection{A spatial estimate for the energy inequality}

In the proof of Proposition~\ref{prop:apriori}, we derive an integrable
upper bound for $Z'(t)$ from \eqref{eq:direct-bound}.
The key is to estimate $\norm{r^{\sigma-1}Ah}_{2}$ while retaining
$\norm{A}_{2}$ as a factor, since the modified energy $Z$ controls
this norm without a time weight.

The difficulty is that $r^{\sigma-1}|h|$ may be unbounded near
a zero of $v$. On the other hand, using $|A|\le r^{\sigma}|h|$
would eliminate $\norm{A}_{2}$ from the estimate.
We overcome this difficulty by taking a local average of $|A|$
where $r$ is small.
In the following lemma, we do not assume that $v$ is a solution of \eqref{eq:ray-nls}.

\begin{lemma}[Spatial estimate for $r^{\sigma-1}Ah$]\label{lem:spatial-improvement}
Let $2/3\le\sigma<1$ and $v\in H^{2}(\R;\C)$.
Then
\begin{equation}\label{eq:spatial-improvement}
   \norm{r^{\sigma-1}Ah}_{2}
   \le C_{\sigma}\norm{A}_{2}
   \norm{h}_{2}^{\frac{3\sigma-2}{2}}\norm{k}_{2}^{\frac{2-\sigma}{2}}.
\end{equation}
\end{lemma}

\begin{proof}
We use the $C^{1}$ representative of $v$.
Recall the definition of $A$ in \eqref{eq:amplitude-slope} and set $P=r^{\sigma-1}Ah$.
The pointwise estimates
\[
   |A|\le r^{\sigma}|h|, \qquad
   |P|\le r^{2\sigma-1}|h|^{2}
\]
follow from $|\Re(\bar{v} h)|\le r|h|$ and the definitions at $r=0$.
In particular, $A\in L^{2}$ since $v\in L^{\infty}$ and $h\in L^{2}$.

If $\norm{k}_{2}=0$, then $h$ is constant and belongs to
$L^{2}(\R)$, so $h=0$ and the estimate follows. Suppose $\norm{k}_{2}>0$ and fix $y\in\R$.
Write $H=|h(y)|$.
Since $P(y)=0$ when $H=0$, we may assume $H>0$.
We first choose an interval on which $h$ stays close to $h(y)$.
Local absolute continuity of $h\in H^{1}(\R)$ gives, for any $s\ge0$,
\[
   |h(y+s)-h(y)| = \left|\int_{y}^{y+s}k(z)\,dz\right|
   \le \sqrt{s}\,\norm{k}_{2}.
\]
Choose $\ell=H^{2}/(16\norm{k}_{2}^{2})$, so that the right side is at most $H/4$
for $0\le s\le\ell$.
The linear increment $\ell h(y)$ has magnitude
$d=\ell H$, and
\begin{equation} \label{eq:displacement}
   |v(y+\ell)-v(y)-\ell h(y)|
   \le\int_{0}^{\ell}|h(y+s)-h(y)|\,ds\le \frac{d}{4}.
\end{equation}
If $r(y)\ge d/4$, the negative exponent $\sigma-1$ gives
\[
   |P(y)|=r(y)^{\sigma-1}H|A(y)|
   \le 4^{1-\sigma}d^{\sigma-1}H|A(y)|.
\]
If $r(y)<d/4$, the displacement estimate \eqref{eq:displacement} yields
\[
   r(y+\ell)\ge d-r(y)-\frac{d}{4}\ge \frac{d}{2}.
\]
Integrating \eqref{eq:amplitude-slope} over $[y,y+\ell]$, we obtain
\begin{align*}
   \frac{1}{\ell} \int_{y}^{y+\ell}|A(z)|\,dz
   &\ge \frac{1}{\ell}\int_{y}^{y+\ell}A(z)\,dz
   = \frac{r(y+\ell)^{\sigma+1}-r(y)^{\sigma+1}}{(\sigma+1)\ell}
   \ge c_{\sigma} d^{\sigma} H,
\end{align*}
where $d/\ell=H$ and
\[
   c_{\sigma}=\frac{2^{-(\sigma+1)}-4^{-(\sigma+1)}}{\sigma+1}>0.
\]
Since $2\sigma-1>0$, it follows that
\begin{align*}
   |P(y)| &\le r(y)^{2\sigma-1}H^{2}
   \le (d^{\sigma-1}H)(d^{\sigma} H)
   \le c_{\sigma}^{-1}d^{\sigma-1}H\,\frac{1}{\ell}\int_{y}^{y+\ell}|A(z)|\,dz.
\end{align*}
Since $[y,y+\ell]$ is contained in $[y-\ell,y+\ell]$, we have
\[
   \frac{1}{\ell}\int_{y}^{y+\ell}|A(z)|\,dz
   \le 2\sup_{L>0} \frac{1}{2L} \int_{y-L}^{y+L}|A(z)|\,dz = 2MA(y),
\]
where $M$ is the centered Hardy--Littlewood maximal operator (see \cite{GrafakosCFA}*{Definition~2.1.1}).
The two cases now give
\begin{equation} \label{eq:spatial-pointwise}
   |P(y)|\le C_{\sigma} d^{\sigma-1}H\bigl(|A(y)|+MA(y)\bigr).
\end{equation}

It remains to bound $d^{\sigma-1}H$ uniformly in $y$.
Since $d=\ell H=H^{3}/(16\norm{k}_{2}^{2})$, we have
\[
   d^{\sigma-1}H=16^{1-\sigma}\norm{k}_{2}^{2-2\sigma}H^{3\sigma-2}.
\]
At $\sigma=2/3$, this is $16^{1/3}\norm{k}_{2}^{2/3}$.
For $\sigma>2/3$ the power of $H$ is positive.
Both $|h|^{2}$ and its derivative $2\Re(\bar{h} k)$ belong to $L^{1}$, so $|h|^{2}$ has limit zero at
$-\infty$. Hence
\[
   H^{2}=2\Re\int_{-\infty}^{y}\bar{h}(z)k(z)\,dz\le2\norm{h}_{2}\norm{k}_{2}.
\]
Substitution and collection of the powers of $\norm{k}_{2}$ give
\begin{align*}
   d^{\sigma-1}H
   \le 16^{1-\sigma}\norm{k}_{2}^{2-2\sigma}(2\norm{h}_{2}\norm{k}_{2})^{\frac{3\sigma-2}{2}}
   = C_{\sigma}\norm{h}_{2}^{\frac{3\sigma-2}{2}}\norm{k}_{2}^{\frac{2-\sigma}{2}}.
\end{align*}
By the $L^{2}$-boundedness of $M$ (see \cite{GrafakosCFA}*{Theorem~2.1.6}), we have
\[
   \norm{MA}_{2}\le C\norm{A}_{2}.
\]
Taking the $L^{2}$ norm in \eqref{eq:spatial-pointwise} and using
this estimate together with the bound on $d^{\sigma-1}H$,
we obtain \eqref{eq:spatial-improvement}.
\end{proof}

\subsection{Estimates for the modulus of \texorpdfstring{$v$}{v}}

\leavevmode
In Section~\ref{subsec:profile} we use the estimate for
$\norm{r(t)-r(s)}_{2}$ to prove that $r(t)$ converges
in $L^{2}$ as $t\to\infty$.
The uniform $L^{\infty}$ bound for $v$ is used to close
the continuity argument in Proposition~\ref{prop:apriori}.

\begin{lemma}\label{lem:amplitude}
Let $v$ be a solution to \eqref{eq:ray-nls} on $[1,T]$.
Then for any $1\le s\le t\le T$,
\begin{equation}\label{eq:modulus-increment}
   \norm{r(t)-r(s)}_{2}\le\frac{1}{2}\int_{s}^{t} \eta^{-2} \norm{v_{yy}(\eta)}_{2}\,d\eta.
\end{equation}
Moreover,
if $\norm{v_{yy}(t)}_{2} \le Bt^{a}$ on $[1,T]$ for some $B\ge0$ and
$0\le a<3/4$, then the estimate
\[
   \sup_{1\le t\le T}\norm{v(t)}_{\infty}\le\norm{v(1)}_{\infty}+C_{a}B
\]
holds, where $C_{a}$ depends only on $a$ and is independent of $T$.
\end{lemma}

\begin{proof}
For fixed $s$, let
\[
   E_{s}(t)= \exp\!\left(i\lambda\int_s^t\tau^{-\sigma}|v(\tau)|^{2\sigma}\,d\tau \right).
\]
This phase factor is $C^1$ in $L^\infty$ by Sobolev embedding and has modulus one.
Since $v$ solves \eqref{eq:ray-nls}, we have
\[
   \frac{d}{dt}(E_s v) = \frac{i}{2t^{2}}E_s v_{yy}.
\]
Integrating the identity over $[s,t]$ and taking the $L^2$ norm,
we conclude \eqref{eq:modulus-increment} because
\[
   \norm{r(t)-r(s)}_2 \le \norm{E_s(t)v(t)-v(s)}_2.
\]

Now assume $\norm{v_{yy}(t)}_{2} \le Bt^{a}$ on $[1,T]$ for some $B\ge0$ and
$0\le a<3/4$.
Sobolev embedding and continuity in $H^{2}$ give
\[
   M_{T} \coloneqq \sup_{1\le t\le T}\norm{v(t)}_{\infty}<\infty.
\]
By the product rule and the Gagliardo--Nirenberg inequality,
\[
   \rho_{yy} = 2|v_{y}|^{2}+2\Re(\bar{v} v_{yy}),\qquad
   \norm{v_{y}}_{4}^{2}\le C\norm{v}_{\infty}\norm{v_{yy}}_{2} .
\]
Using \eqref{eq:density} for $\rho_{t}$ and the two formulas above
for $\rho_{yy}$, we obtain
\begin{align*}
   \norm{\rho_{t}(t)}_{2}&\le t^{-2}\norm{v(t)}_{\infty} \norm{v_{yy}(t)}_{2}\le M_{T}B t^{a-2},\\*
   \norm{\rho_{yy}(t)}_{2}&\le 2\norm{v_{y}(t)}_{4}^{2}+2\norm{v(t)}_{\infty} \norm{v_{yy}(t)}_{2}
   \le C M_{T}B t^{a}.
\end{align*}
For $1\le\tau\le t\le\min(2\tau,T)$,
we integrate the bound on $\rho_{t}$ and use the bound on $\rho_{yy}$
at both endpoints to obtain
\begin{align*}
   \norm{\rho(t)-\rho(\tau)}_{2}
   &\le M_{T}B\int_{\tau}^{t} \eta^{a-2}\,d\eta
   \le M_{T}B(t-\tau)\tau^{a-2}\le M_{T}B\tau^{a-1},\\*
   \norm{\rho_{yy}(t)-\rho_{yy}(\tau)}_{2} &\le C M_{T}B(t^{a}+\tau^{a})\le C(1+2^{a})M_{T}B\tau^{a}.
\end{align*}
The Gagliardo--Nirenberg inequality now yields
\begin{equation*}
   \norm{\rho(t)-\rho(\tau)}_{\infty}
   \le C\norm{\rho(t)-\rho(\tau)}_{2}^{\frac{3}{4}} \norm{\rho_{yy}(t)-\rho_{yy}(\tau)}_{2}^{\frac{1}{4}}
   \le C_{a} M_{T}B\,\tau^{a-\frac{3}{4}}.
\end{equation*}
Given $t\in[1,T]$, choose the integer $n\ge0$ with $2^{n}\le t<2^{n+1}$.
Sum the increments over the full dyadic intervals up to $2^{n}$ and the last interval  $[2^{n},t]$.
Since $a<3/4$,
\begin{align*}
   \norm{\rho(t)-\rho(1)}_{\infty}
   &\le\sum_{j=0}^{n-1}\norm{\rho(2^{j+1})-\rho(2^{j})}_{\infty}
   +\norm{\rho(t)-\rho(2^{n})}_{\infty} \\
   &\le C_{a} M_{T}B\sum_{j=0}^{n}2^{j(a-\frac{3}{4})} \\
   &\le \frac{C_{a} M_{T}B}{1-2^{a-\frac{3}{4}}}
   = C_{a}' M_{T}B.
\end{align*}
We now write $C_{a}$ for $C_{a}'$ and put $m_{1}=\norm{v(1)}_{\infty}$.
Then
\[
   \norm{v(t)}_{\infty}^{2}=\norm{\rho(t)}_{\infty}\le m_{1}^{2}+C_{a} M_{T}B.
\]
Taking the supremum over $[1,T]$ yields
\[
   (M_{T}-m_{1})(M_{T}+m_{1})=M_{T}^{2}-m_{1}^{2}\le C_{a} B M_{T},
\]
where $C_{a}$ is independent of $T$. If $M_{T}>0$, the inequality $M_{T}+m_{1} \ge M_{T}$ gives $M_{T}\le m_{1}+C_{a}B$.
The same inequality holds when $M_{T}=0$.
\end{proof}

\subsection{Long-time bounds for small data}

\begin{proposition}[Long-time bounds for $v$]\label{prop:apriori}
Let $\lambda>0$ and $4/5<\sigma<1$.
There exists $\varepsilon_{0}>0$ such that if
$\varepsilon\coloneqq\norm{u_{0}}_{\mathcal{F}H^{2}}\le\varepsilon_{0}$,
then $v$, defined by \eqref{eq:ray-transform}, satisfies
\[
   \norm{v(t)}_\infty\le C\varepsilon,\qquad
   \norm{v_y(t)}_2\le C\varepsilon t^{1-\sigma},\qquad
   \norm{v_{yy}(t)}_2\le C\varepsilon t^{1-\sigma/2}
\]
for all $t\ge1$.
\end{proposition}

\begin{proof}
If $\varepsilon=0$, uniqueness gives $u=0$.
Suppose $0<\varepsilon\le1$. Since $\norm{u_{0}}_{2}\le1$,
Lemma~\ref{lem:physical} and Corollary~\ref{cor:physical} with $M=1$
give a global solution whose transform $v$ solves \eqref{eq:ray-nls}
with $\norm{v(1)}_{H^{2}}\le C\varepsilon$.
By Sobolev embedding and the definition of $A$ in \eqref{eq:amplitude-slope},
\begin{equation*}
   \norm{A(1)}_{2} \le \norm{v(1)}_{\infty}^{\sigma} \norm{v_{y}(1)}_{2}
   \le C\varepsilon^{\sigma+1}
\end{equation*}
and
\begin{equation*}
   Z(1) \le C(\varepsilon^{2}+\varepsilon^{2\sigma+2})\le C_{0}\varepsilon^{2},
\end{equation*}
where $C_{0}$ depends only on $\lambda$ and $\sigma$.

Fix $K=\max(1,2\sqrt{C_{0}})$, so that $Z(1)\le K^{2}\varepsilon^{2}/4$.
Suppose
\[
   \sup_{1 \le t \le T} Z(t) \le K^{2}\varepsilon^{2}
\]
for some $1<T<\infty$.
We improve this bound uniformly in $T$.
Since $\lambda>0$, the definition of $Z$ in \eqref{eq:modified-energy} implies
\[
   \norm{A(t)}_{2} \le \frac{K\varepsilon}{\sqrt{2\sigma\lambda}},\qquad
   \norm{v_{yy}(t)}_{2} \le\sqrt{2}K\varepsilon t^{1-\frac{\sigma}{2}}.
\]
The exponent $a \coloneqq 1-\sigma/2$ lies in $[0,3/4)$. Thus
Lemma~\ref{lem:amplitude} with $B=\sqrt{2}K\varepsilon$ yields
\[
   \sup_{1\le t\le T}\norm{v(t)}_{\infty}
   \le\norm{v(1)}_{\infty}+C_{a}\sqrt{2}K\varepsilon\le C_{K}\varepsilon .
\]
Here and below $C_{K}$ depends only on $K$, $\lambda$ and $\sigma$.
With these bounds on $\norm{v}_{\infty}$ and $\norm{A}_{2}$, \eqref{eq:first-bound} of Lemma~\ref{lem:first-derivative} gives
\begin{align*}
   \norm{v_{y}(t)}_{2} - \norm{v_{y}(1)}_{2}
   &\le 2\sigma\lambda \int_{1}^{t} s^{-\sigma}
   \norm{v(s)}_{\infty}^{\sigma}\norm{A(s)}_{2}\,ds \\
   &\le C_{K}\varepsilon^{\sigma+1}\int_{1}^{t} s^{-\sigma}\,ds
   = C_{K}\varepsilon^{\sigma+1}\frac{t^{1-\sigma}-1}{1-\sigma}.
\end{align*}
Since $\norm{v_{y}(1)}_{2} \le C\varepsilon$, $\varepsilon\le1$ and $t\ge1$,
we have
\begin{equation*}
   \norm{v_{y}(t)}_{2} \le C\varepsilon + C_{K}\varepsilon^{\sigma+1}t^{1-\sigma}
   \le C_{K}\varepsilon t^{1-\sigma}.
\end{equation*}
Since $2/3\le\sigma<1$, applying the spatial estimate \eqref{eq:spatial-improvement} to \eqref{eq:direct-bound} gives
\[
   Z'(t)\le Ct^{-2} \norm{v_{yy}(t)}_{2} \norm{(r^{\sigma-1}Ah)(t)}_{2}
   \le Ct^{-2}\norm{A(t)}_{2} \norm{v_{y}(t)}_{2}^{\frac{3\sigma-2}{2}}\norm{v_{yy}(t)}_{2}^{\frac{4-\sigma}{2}}.
\]
Substituting the bounds for $\norm{A}_{2}$,
$\norm{v_{y}}_{2}$ and $\norm{v_{yy}}_{2}$, we find
\[
Z'(t)\le C_{K}\varepsilon^{\sigma+2}t^{-1-\delta},
\qquad \delta=\frac{\sigma(5\sigma-4)}{4},
\]
where the powers of $\varepsilon$ and $t$ are
\begin{align*}
   1+\frac{3\sigma-2}{2}+\frac{4-\sigma}{2}
   &=\sigma+2,\\
   -2+\frac{3\sigma-2}{2}(1-\sigma)+\frac{4-\sigma}{2}\left(1-\frac{\sigma}{2}\right)
   &=-1-\frac{\sigma(5\sigma-4)}{4}.
\end{align*}
Since $\sigma>4/5$, we have $\delta>0$ and
\[
   \int_{1}^{t} s^{-1-\delta}\,ds \le \frac{1}{\delta}.
\]
Since $Z\in C^{1}([1,T])$ by Proposition~\ref{prop:cancellation}, we can
integrate the differential inequality for $Z$ over $[1,t]$ to obtain
\[
   Z(t)\le Z(1)+C_{K}\varepsilon^{\sigma+2}\int_{1}^{t} s^{-1-\delta}\,ds
   \le \left(C_{0}+\frac{C_{K}}{\delta}\varepsilon^{\sigma}\right)\varepsilon^{2} .
\]
Choose $0<\varepsilon_{0}\le1$ so that
\[
   \frac{C_{K}}{\delta}\varepsilon_{0}^{\sigma}\le \frac{K^{2}}{4}.
\]
This choice depends only on $\lambda$ and $\sigma$. Since $C_{0}\le K^{2}/4$, we obtain
\[
   \sup_{1\le t\le T}Z(t)\le \frac{1}{2}K^{2}\varepsilon^{2}
\]
for any $\varepsilon \in (0, \varepsilon_{0}]$.
By Proposition~\ref{prop:cancellation}, $Z$ is continuous.
If $Z$ first reached $K^{2}\varepsilon^{2}$ at some $T_{*}>1$,
the improved bound on $[1,T_{*}]$ would imply
$Z(T_{*})\le K^{2}\varepsilon^{2}/2$, a contradiction.
Thus $Z(t)\le K^{2}\varepsilon^{2}$ for all $t\ge1$.
In particular,
\[
   \norm{v(t)}_\infty\le C\varepsilon,\qquad
   \norm{v_y(t)}_2\le C\varepsilon t^{1-\sigma},\qquad
   \norm{v_{yy}(t)}_2\le C\varepsilon t^{1-\sigma/2}
\]
for all $t\ge1$.
\end{proof}

\section{Modified scattering and growth of the weighted norms}\label{sec:direct-scatter}
\subsection{Construction of the asymptotic profile}\label{subsec:profile}

\begin{proof}[Proof of Theorem~\ref{thm:main}]
Take $\varepsilon_{0}$ as in Proposition~\ref{prop:apriori} and suppose that
$\varepsilon=\norm{u_{0}}_{\mathcal{F}H^{2}}\le\varepsilon_{0}$.
By Lemma~\ref{lem:physical}, there exists a unique global
solution $u$ in the stated class, and
$\norm{u(t)}_2=\norm{u_0}_2$ for all $t\in\R$.
Proposition~\ref{prop:apriori} and \eqref{eq:ray-norms} give
\eqref{eq:u-decay}--\eqref{eq:j2-bound}.
It remains to construct the asymptotic profile $W$, prove
\eqref{eq:uas}, and establish uniqueness.

The phase correction in \eqref{eq:uas} depends only on $|W|$.
We therefore begin with the modulus $r(t)=|v(t)|$.
For $t\ge1$, Proposition~\ref{prop:apriori} gives
\[
   \norm{v(t)}_\infty\le C\varepsilon,\qquad
   \norm{v_{yy}(t)}_2\le C\varepsilon t^{1-\sigma/2}.
\]
For $t_{2}\ge t\ge1$, we apply \eqref{eq:modulus-increment}
and use the bound on $\norm{v_{yy}(s)}_{2}$ to obtain
\[
   \norm{r(t_{2})-r(t)}_{2}
   \le \frac{1}{2} \int_{t}^{t_{2}} s^{-2} \norm{v_{yy}(s)}_{2}\,ds
   \le C\varepsilon \int_{t}^{t_{2}} s^{-1-\frac{\sigma}{2}}\,ds
   \le \frac{2C}{\sigma}\varepsilon t^{-\frac{\sigma}{2}}.
\]
Since the right-hand side tends to zero as $t\to\infty$, uniformly for $t_{2}\ge t$,
$r(t)$ is Cauchy in $L^{2}$. Denote its limit by $r_{\infty}$.
Letting $t_{2}\to\infty$ and using $\norm{r(t)}_{2}=\norm{v(t)}_{2}=\norm{u_{0}}_{2}$, we obtain
\[
   \norm{r(t)-r_{\infty}}_{2}\le C\varepsilon t^{-\frac{\sigma}{2}},\qquad
   \norm{r_{\infty}}_{2}= \norm{u_{0}}_{2}.
\]
Along a sequence $t_{n}\to\infty$, $r(t_{n})$ converges to $r_{\infty}$ almost everywhere.
Letting $n\to\infty$ in $0\le r(t_{n})\le C\varepsilon$ gives $0\le r_{\infty}\le C\varepsilon$.

We now use $r_{\infty}$ to correct the phase of $v$. Set
\[
   \Lambda_{\sigma}(t)=\int_{1}^{t} s^{-\sigma}\,ds=\frac{t^{1-\sigma}-1}{1-\sigma},
   \qquad b(t)= e^{i\lambda\Lambda_{\sigma}(t)r_{\infty}^{2\sigma}}v(t).
\]
On each finite interval $[1,T]$, the phase factor $e^{i\lambda\Lambda_{\sigma}(t)r_{\infty}^{2\sigma}}$ is $C^{1}$ in time with values in $L^{\infty}$, since $r_{\infty}$ is bounded.
By Corollary~\ref{cor:physical}, $v\in C^{1}([1,T];L^{2})$.
The product rule in $L^{2}$ and \eqref{eq:ray-nls} give
\begin{equation*}
   e^{-i\lambda\Lambda_{\sigma}(t)r_{\infty}^{2\sigma}} b_{t}
   =v_{t}+i\lambda t^{-\sigma}r_{\infty}^{2\sigma}v
   =\frac{i}{2t^{2}}v_{yy}
   -i\lambda t^{-\sigma}(r^{2\sigma}-r_{\infty}^{2\sigma})v .
\end{equation*}
To bound $(r^{2\sigma}-r_{\infty}^{2\sigma})v$ in $L^{2}$, we use the
estimate for $\norm{r(t)-r_{\infty}}_{2}$.
Since $2\sigma>1$, the derivative of $s^{2\sigma}$ on $[0,C\varepsilon]$ is bounded by $2\sigma(C\varepsilon)^{2\sigma-1}$.
The mean value theorem therefore gives
\[
   \norm{(r^{2\sigma}-r_{\infty}^{2\sigma})v}_{2}
   \le C\varepsilon^{2\sigma-1}\norm{v(t)}_{\infty}\norm{r(t)-r_{\infty}}_{2}
   \le C\varepsilon^{2\sigma+1}t^{-\frac{\sigma}{2}}.
\]
It follows that
\begin{equation} \label{eq:b-derivative}
   \norm{b_{t}(t)}_{2}
   \le \frac{1}{2t^{2}}\norm{v_{yy}(t)}_{2} + \lambda t^{-\sigma}
   \norm{(r^{2\sigma}-r_{\infty}^{2\sigma})v}_{2}
   \le C\varepsilon t^{-1-\frac{\sigma}{2}}
   +C\varepsilon^{2\sigma+1}t^{-\frac{3\sigma}{2}}.
\end{equation}
The first term is integrable for $\sigma>0$ and the second for $\sigma>2/3$.
Thus, given the bounds $\norm{v(t)}_\infty\lesssim\varepsilon$ and
$\norm{v_{yy}(t)}_2\lesssim\varepsilon t^{1-\sigma/2}$, the proof of modified
scattering in Theorem~\ref{thm:main} works for $2/3<\sigma<1$.
Proposition~\ref{prop:apriori} provides these bounds for $4/5<\sigma<1$.
For $t_{2}\ge t\ge1$, integration in time yields
\[
   \norm{b(t_{2})-b(t)}_{2}\le\int_{t}^{\infty}\norm{b_{t}(s)}_{2}\,ds
   \le \frac{2C\varepsilon}{\sigma}t^{-\frac{\sigma}{2}}
   +\frac{2C\varepsilon^{2\sigma+1}}{3\sigma-2}t^{1-\frac{3\sigma}{2}}.
\]
The right-hand side tends to zero,
so there exists $W\in L^{2}$ such that
$b(t) \rightarrow W$ in $L^{2}$ as $t\to\infty$.
Letting $t_{2}\to\infty$ in the preceding estimate and using $\sigma<1$ and
$\varepsilon\le1$, we obtain
\[
   \norm{b(t)-W}_{2}\le C\varepsilon t^{1-\frac{3}{2}\sigma}
\]
for any $t\ge1$.
Since $|b(t)|=r(t)$, the triangle inequality gives
$\norm{r(t)-|W|}_{2}\le\norm{b(t)-W}_{2}$.
Thus $r(t)\to |W|$ in $L^{2}$, and hence $|W|=r_{\infty}$ almost everywhere.
This shows $\norm{W}_{2}= \norm{u_{0}}_{2}$ and $\norm{W}_{\infty} \le C\varepsilon$.
The isometry of the transform \eqref{eq:ray-transform} in $L^{2}$ now leads to the rate in \eqref{eq:uas}, since
\begin{align*}
   \norm{u(t)- (it)^{-\frac{1}{2}} e^{\frac{ix^{2}}{2t}} W\!\left(\frac{x}{t}\right)
   \exp\!\left[-i\lambda\abs{W\!\left(\frac{x}{t}\right)}^{2\sigma} \Lambda_{\sigma}(t) \right]}_{2}
   &= \norm{v(t)-e^{-i\lambda\Lambda_{\sigma}(t)|W|^{2\sigma}}W}_{2} \\
   &=\norm{b(t)-W}_{2}.
\end{align*}

To prove uniqueness, suppose that \eqref{eq:uas} also holds with $W$
replaced by $\widetilde{W}\in L^{2}$.
By \eqref{eq:ray-transform},
\[
   \norm{r(t)-|\widetilde{W}|}_{2}
   \le\norm{v(t)-e^{-i\lambda\Lambda_{\sigma}(t)|\widetilde{W}|^{2\sigma}}
   \widetilde{W}}_{2} \longrightarrow 0.
\]
Thus $|\widetilde{W}|=r_{\infty}$ almost everywhere.
The norm on the right is therefore $\norm{b(t)-\widetilde{W}}_{2}$, whence
$\widetilde{W}=W$.
\end{proof}

\begin{proof}[Proof of the conditional assertion in Remark~\ref{rem:weight-growth}]
By \eqref{eq:ray-norms} and the assumed bound,
\[
   \norm{v_{yy}(t)}_{2}=\norm{J(t)^{2}u(t)}_{2}
   \le M\varepsilon t^{2-2\sigma}
   \le M\varepsilon t^{1-\sigma/2}
\]
for any $t\ge1$.
Here $2-2\sigma\le1-\sigma/2<3/4$. Thus Lemma~\ref{lem:amplitude} and Corollary~\ref{cor:physical} give
\[
   \sup_{t\ge1}\norm{v(t)}_{\infty}
   \le\norm{v(1)}_{\infty}+C_{\sigma}M\varepsilon
   \le C_{M,\lambda,\sigma}\varepsilon.
\]
To construct $W$ in the proof of Theorem~\ref{thm:main},
we used only the bounds on $\norm{v(t)}_{\infty}$ and
$\norm{v_{yy}(t)}_{2}$ from Proposition~\ref{prop:apriori}.
Since the nonlinear term in $b_{t}$ is
$O(t^{-3\sigma/2})$ in $L^{2}$ (see \eqref{eq:b-derivative}) and hence integrable for $\sigma>2/3$,
the same argument gives a unique profile satisfying \eqref{eq:uas}.
\end{proof}

\begin{remark}[Fourier representation]\label{rem:fourier}
Let $u$ be the solution in Theorem~\ref{thm:main}.
To compare $v(t)$ with the Fourier profile $\mathcal{F} U(-t)u(t)$
used by Hayashi and Naumkin \cite{HN98}, we apply the factorization
\[
   U(t)=  \mathcal{M}(t)\mathcal{D}(t)\mathcal{F}  \mathcal{M}(t)
\]
for $t\ge1$.
Since
$u(t)= \mathcal{M}(t)\mathcal{D}(t)v(t)$ by \eqref{eq:ray-transform},
we have $v(t)=\mathcal{D}(t)^{-1} \mathcal{M}(t)^{-1}u(t)$ and hence
\[
   \mathcal{F} U(-t)u(t)=\mathcal{F}  \mathcal{M}(t)^{-1}\mathcal{F}^{-1}v(t)
   = U \left( \frac{1}{t} \right) v(t).
\]
Using $|e^{-i \theta}-1|\le |\theta|$ for $\theta \in \R$, Plancherel's theorem
and Proposition~\ref{prop:apriori}, we obtain
\begin{equation*}
   \norm{\mathcal{F} U(-t)u(t)-v(t)}_{2}
   =\norm{(e^{-\frac{i\xi^{2}}{2t}}-1)\widehat{v(t)}(\xi)}_{2}
   \le \frac{1}{2t} \norm{v_{yy}(t)}_{2} \lesssim\varepsilon t^{-\frac{\sigma}{2}}.
\end{equation*}
Adding this error to the estimate for $\norm{b(t)-W}_{2}$ gives
\[
   \norm{\mathcal{F} U(-t)u(t)-e^{-i\lambda\Lambda_{\sigma}(t)|W|^{2\sigma}}W}_{2}
   \lesssim\varepsilon t^{-\frac{\sigma}{2}}+\varepsilon^{2\sigma+1}t^{1-\frac{3\sigma}{2}}.
\]
Since the phase factor has modulus one, Plancherel's theorem and the preceding bound give
\begin{align*}
   \norm{\mathcal{F}^{-1}\!\left[e^{i\lambda\Lambda_{\sigma}(t)|W|^{2\sigma}}
   \mathcal{F}U(-t)u(t)\right]-\mathcal{F}^{-1}W}_{2}
   = \norm{\mathcal{F}U(-t)u(t)-e^{-i\lambda\Lambda_{\sigma}(t)|W|^{2\sigma}}W}_{2} \rightarrow 0
\end{align*}
as $t\to\infty$.
This convergence identifies $u_{+} \coloneqq \mathcal{F}^{-1}W$ as the modified scattering state.
\end{remark}

\subsection{Lower bounds for the weighted norms}

\begin{proof}[Proof of Proposition~\ref{prop:weight-growth}]
Set $h=v_y$ and $k=v_{yy}$.
We first show that a fixed bounded interval contains at least half the mass
of $v(t)$ for all $t\ge1$.
To this end, we use the Hamiltonian $\mathcal{E}_t$ defined in
\eqref{eq:hamiltonian} and write $\mathcal{E}(t)\coloneqq\mathcal{E}_t(v(t))$.
Integrating by parts in \eqref{eq:first-derivative} and using \eqref{eq:ray-nls}, we obtain
\[
   \frac12\frac{d}{dt}\norm{h}_2^2
   =-\lambda t^{-\sigma}\Im\int_{\R}\bar k F(v)\,dy
   =-\Re\int_{\R}\bar k v_t\,dy.
\]
Differentiating the nonlinear term in $\mathcal{E}(t)$ using
Corollary~\ref{cor:physical}, we find
\begin{align*}
   \mathcal{E}'(t) &=\frac{\sigma-2}{2}t^{\sigma-3}\norm{h}_2^2
   +2\Re\int_{\R}\overline{\left(-\frac12t^{\sigma-2}k
   +\lambda|v|^{2\sigma}v\right)}v_t\,dy
   =\frac{\sigma-2}{2}t^{\sigma-3}\norm{h}_2^2,
\end{align*}
since the expression in parentheses equals $it^\sigma v_t$.
To estimate the change in local mass, we use the bound
\[
   \frac12 t^{\sigma-2}\norm{h(t)}_2^2\le\mathcal{E}(t)\le\mathcal{E}(1),
\]
where the first inequality follows from $\lambda>0$. Thus
\[
   \norm{h(t)}_2\le\sqrt{2\mathcal{E}(1)}\,t^{1-\sigma/2}.
\]

Choose $0 \le \chi \le 1$ in $C_{0}^\infty(\R)$ equal to one on $[-1,1]$
and supported in $[-2,2]$, and set $\chi_{R}(y)=\chi(y/R)$.
The density identity \eqref{eq:density} reads
$\partial_t|v|^2=-t^{-2}\partial_y\Im(\bar v h)$.
Hence
\[
   \left|\frac{d}{dt}\int_{\R}\chi_R|v|^2\,dy\right|
   \le t^{-2}\norm{\chi_R'}_\infty \norm{u_0}_{2} \norm{h(t)}_2
   \le \frac{C}{R}t^{-1-\sigma/2},
\]
with $C$ independent of $R$ and $t$.
Integrating from $1$ to $t$, we obtain
\[
   \int_{\R}\chi_R|v(t)|^2\,dy
   \ge \int_{\R}\chi_R|v(1)|^2\,dy-\frac{2C}{\sigma R}
   \qquad (t\ge1).
\]
The right-hand side is independent of $t$ and tends to
$\norm{v(1)}_2^2=\norm{u_0}_2^2>0$ as $R\to\infty$.
Fix $R$ large enough that this lower bound is at least $\norm{u_0}_2^2/2$.
Since $0\le\chi_R\le1$ and $\chi_R$ is supported in $I=[-2R,2R]$, we have
\[
   \int_I|v(t)|^2\,dy \ge \frac{\norm{u_0}_2^2}{2}
   \qquad\text{for all }t\ge1.
\]

To turn the mass bound on $I$ into a lower bound for $\norm{h(t)}_2$,
choose $\phi(y)=\arctan y$ and define the weighted momentum
\begin{equation}\label{eq:local-momentum-bound}
   P(t)=\Im\int_{\R}\phi\bar{v}h\,dy,\qquad
   |P(t)|\le\norm{\phi}_{\infty}\norm{u_0}_{2}\norm{h(t)}_{2}.
\end{equation}
For $t,t+\tau\ge1$ and $\tau\ne0$, expand $P(t+\tau)-P(t)$
and integrate the term containing $h(t+\tau)-h(t)$ by parts in $y$.
This gives
\[
   \frac{P(t+\tau)-P(t)}{\tau}
   =\Im\int_{\R}
   \overline{\frac{v(t+\tau)-v(t)}{\tau}}\,
   \bigl[\phi(h(t+\tau)+h(t))+\phi'v(t)\bigr]\,dy.
\]
By Corollary~\ref{cor:physical}, the difference quotient of $v$
converges to $v_{t}(t)$ in $L^{2}$, and $h(t+\tau)\to h(t)$ in $L^{2}$.
Since $\phi$ and $\phi'$ are bounded, letting $\tau\to0$ gives
\[
   P'(t)=\Im\int_{\R}\overline{v_{t}}(2\phi h+\phi'v)\,dy.
\]

Write $\rho=|v|^2$. By \eqref{eq:ray-nls},
\[
   v_t = \frac{i}{2t^{2}}k - i\lambda t^{-\sigma}\rho^\sigma v.
\]
We substitute this expression into the formula for $P'(t)$ and integrate
by parts using $2\Re(\bar k h)=(|h|^2)_y$,
$2\Re(\bar k v)=\rho_{yy}-2|h|^2$ and
$(\rho^{1+\sigma})_y=(1+\sigma)\rho^\sigma\rho_y$. This yields
\[
   P'(t)=\frac1{t^2}\int_{\R}\phi'|h|^2\,dy
   -\frac1{4t^2}\int_{\R}\phi'''\rho\,dy
   +\frac{\lambda\sigma}{1+\sigma}t^{-\sigma}
   \int_{\R}\phi'\rho^{1+\sigma}\,dy .
\]
These integrations by parts are valid since $\rho\in W^{2,1}$,
$|h|^2,\rho^{1+\sigma}\in W^{1,1}$ and $\phi$ has bounded derivatives.
The first term is nonnegative since $\phi'\ge0$. For the second term,
mass conservation gives
\begin{equation*}
   \abs{\frac1{4t^2}\int_{\R}\phi'''\rho\,dy}
   \le \frac{1}{4t^2} \norm{\phi'''}_\infty \norm{u_{0}}_{2}^2.
\end{equation*}
Since $\phi'>0$ on $I$, H\"older's
inequality and the mass bound imply
\[
   \int_{\R}\phi'\rho^{1+\sigma}\,dy
   \ge (\min_I\phi')|I|^{-\sigma}
\left(\int_I|v(t)|^2\,dy\right)^{1+\sigma}
   \ge (\min_I\phi')|I|^{-\sigma} \left( \frac{\norm{u_{0}}_{2}^{2}}{2} \right)^{1+\sigma}>0 .
\]
As $\lambda>0$ and $t^{-2}=o(t^{-\sigma})$, there exist $c_0>0$ and
$T_0\ge1$ such that $P'(t)\ge c_0t^{-\sigma}$ for $t\ge T_0$.
Integrating over $[T_{0},t]$, we get
\[
   P(t)\ge P(T_{0})+c_{0}\frac{t^{1-\sigma}-T_{0}^{1-\sigma}}{1-\sigma}.
\]
Since $\sigma<1$, we have $P(t)\ge c_{1}t^{1-\sigma}$ for all sufficiently
large $t$. Combining this lower bound with \eqref{eq:local-momentum-bound}
gives $\norm{h(t)}_{2}\ge c_{2}t^{1-\sigma}$.
Finally, integration by parts yields
\[
   c_{2}^{2}t^{2-2\sigma}\le\norm{h(t)}_{2}^{2}
   =-\Re\int_{\R}\bar{v}k\,dy\le \norm{u_{0}}_{2}\norm{k(t)}_{2}.
\]
Both lower bounds now follow from \eqref{eq:ray-norms}.
\end{proof}

\section*{Acknowledgments}
H.M. was supported by JSPS KAKENHI Grant Numbers JP22K13941 and JP26K00612.

\section*{Use of AI tools}
Through extended discussions with GPT-6.2 (OpenAI), the author discovered how to adapt the modified energy of \cite{KM26} to the initial value problem.
Further discussions helped the author clarify the assumptions and conclusions of several lemmas and propositions and simplify their proofs.
The model also helped identify possible gaps in selected proofs and improve the English presentation.
The author independently verified all mathematical content and takes full responsibility for the final manuscript.

\end{document}